# The Herzog–Schönheim conjecture for almost simple groups

C. Braxton Owens[1] and Gus L. W. Hart[2]

[1]Department of Computer Science, Brigham Young University, Provo, Utah 84602, USA
[2]Department of Physics and Astronomy, Brigham Young University, Provo, Utah 84602, USA

**Abstract.** Herzog and Schönheim conjectured in 1974 that in every partition of a group into at least two cosets of subgroups, two of the cosets come from subgroups of the same index. We prove the conjecture for every finite almost simple group; for socles $P\Omega_8^+(p^f)$ with $p$ odd and $f \geq 60$ the proof uses Menon's unrefereed preprint on solvable groups. The proof is a reduction through a normal subgroup $N$: if $G/N$ satisfies the conjecture and $\kappa(G/N) \cdot (\mathcal{J}(N) - 1) < 1$, where $\kappa$ is the number of subgroup indices and $\mathcal{J}$ the sum of their reciprocals, then $G$ satisfies the conjecture. We apply this criterion and two refinements of it with $N$ the socle, using the classification of finite simple groups, the bounds of Garonzi and Margolis on $\mathcal{J}(S)$, and computations in GAP for the socles of order at most $10^7$ and for 18 larger ones. The second refinement also proves the conjecture for every extension of a nonabelian finite simple group by a group of prime-power order.

**Keywords.** Coset partition, Herzog–Schönheim conjecture, almost simple group, subgroup index.

**Mathematics Subject Classification (2020).** 20D60; 20D05, 11B25.

## 1 Introduction

A *coset partition* of a group $G$ is a collection of left cosets $g_1H_1, ..., g_kH_k$ of subgroups of $G$, with $k \geq 2$, such that every element of $G$ lies in exactly one of them.

**Conjecture (Herzog–Schönheim [15]).** *In a coset partition $g_1H_1, ..., g_kH_k$ of a group by subgroups of finite index, $H_i$ and $H_j$ have the same index for some $i \neq j$.*

The *index* $[G : H] = |G| \; / \; |H|$ of a subgroup $H$ is the number of its cosets, so a coset of a subgroup of index $d$ holds exactly the fraction $1/d$ of the group. The conjecture says that a group cannot be cut into cosets that all have different sizes.

**Example 1** ($\mathbb{Z}_8$)**.** Take the integers mod 8, $\mathbb{Z}_8$. It has four subgroups: all of $\mathbb{Z}_8$, the even numbers $\{0, 2, 4, 6\}$, the pair $\{0, 4\}$, and $\{0\}$ alone. Their indices are 1, 2, 4 and 8. A coset of a subgroup $H$ is a shifted copy $g + H$. The table shows four cosets, one in each row, and marks the elements that each contains.

| **coset** | **index** | 0 | 1 | 2 | 3 | 4 | 5 | 6 | 7 |
| --- | --- | --- | --- | --- | --- | --- | --- | --- | --- |
| $0 + \{0, 2, 4, 6\}$ | 2 | ■ | | ■ | | ■ | | ■ | |
| $1 + \{0, 4\}$ | 4 | | ■ | | | | ■ | | |
| $3 + \{0\}$ | 8 | | | | ■ | | | | |
| $7 + \{0\}$ | 8 | | | | | | | | ■ |
| times covered | | 1 | 1 | 1 | 1 | 1 | 1 | 1 | 1 |

Every element lies in exactly one of the four cosets, so they form a coset partition of $\mathbb{Z}_8$:

$$\mathbb{Z}_8 = \{0, 2, 4, 6\} \cup \{1, 5\} \cup \{3\} \cup \{7\}.$$

Its indices are 2, 4, 8 and 8, and the fractions of the group that the cosets cover add up to 1: $\frac{1}{2} + \frac{1}{4} + \frac{1}{8} + \frac{1}{8} = 1$. The index 8 occurs twice, as the conjecture says it must.

**Example 2** ($S_3$)**.** Let $G = S_3$, the six symmetries of a triangle. Write $r$ for a rotation of order 3 and $s$ for a reflection, so the elements are $e, r, r^2, s, rs, r^2s$. One coset partition of $S_3$ is the rotation subgroup $\{e, r, r^2\}$, of index 2, together with the three single reflections, each of index 6:

| | | | | | |
|---|---|---|---|---|---|
| $e$ | $r$ | $r^2$ | $s$ | $rs$ | $r^2s$ |

The fractions add up to $\frac{1}{2} + \frac{1}{6} + \frac{1}{6} + \frac{1}{6} = 1$, and the index 6 repeats. $S_3$ also has subgroups of index 3, and $\frac{1}{2} + \frac{1}{3} + \frac{1}{6} = 1$, so the sizes alone would allow a coset partition with the distinct indices 2, 3 and 6. But the pieces do not fit. The only subgroup of index 2 is the rotation subgroup, and a coset of index 3 holds one rotation and one reflection, so it overlaps a coset of index 2 or leaves a gap. For instance, take $\{e, r, r^2\}$, the coset $\{r, rs\}$ of $\{e, s\}$, and the single element $\{r^2s\}$:

| | $e$ | $r$ | $r^2$ | $s$ | $rs$ | $r^2s$ |
|---|---|---|---|---|---|---|
| index 2 | | | | | | |
| index 3 | | | | | | |
| index 6 | | | | | | |
| times covered | 1 | **2** | 1 | **0** | 1 | 1 |

The element $r$ is covered twice and $s$ is not covered. So a proof of the conjecture has to use how cosets sit inside the group, and not only their sizes.

We say that $G$ *satisfies the conjecture* if no coset partition of $G$ has pairwise distinct indices. For $G = \mathbb{Z}$ this is the theorem of Mirsky and Newman and of Davenport and Rado on partitions of the integers into arithmetic progressions [9, 25]. Korec and Znám showed that the conjecture reduces to finite groups [19], and all groups in this paper are finite.

The conjecture is known for the following classes of finite groups.

- Nilpotent groups [3].
- Pyramidal groups, which include all supersolvable groups [4].
- Groups of order below 1440 [21], and recently all groups of order below 2000 [16].
- Simple groups and symmetric groups [11].
- Solvable groups, by a recent preprint of Menon with a formal proof in Lean [23].

There are also results about the coset partitions themselves. Sun showed that no two cosets of a coset partition have coprime indices [28]. Akman and Sissokho proved the conjecture for coset partitions that use at most seven different subgroups [1]. Chouraqui studies the conjecture for free groups [7].

Garonzi and Margolis prove their theorem by a count, which is the starting point of this paper. Write $\mathrm{Ind}(K)$ for the set of indices of the subgroups of a group $K$, and put

$$\mathcal{J}(K) = \sum_{m \in \operatorname{Ind}(K)} \frac{1}{m}.$$

**Example 3** ($\mathcal{J}(\mathbb{Z}_8)$)**.** The subgroups of $\mathbb{Z}_8$ have indices 1, 2, 4 and 8, so $\operatorname{Ind}(\mathbb{Z}_8) = \{1, 2, 4, 8\}$ and

$$\mathcal{J}(\mathbb{Z}_8) = 1 + \frac{1}{2} + \frac{1}{4} + \frac{1}{8} = \frac{15}{8}.$$

Now compare this with a coset partition, in which the fractions $1/d$ add up to 1. If its indices are all different, they are distinct elements of $\operatorname{Ind}(G)$, none equal to 1, so the fractions are distinct terms of $\mathcal{J}(G) - 1$ and add up to at most $\mathcal{J}(G) - 1$. A coset partition with distinct indices therefore needs $\mathcal{J}(G) - 1 \geq 1$.

For $\mathbb{Z}_8$ this fails, since $\mathcal{J}(\mathbb{Z}_8) - 1 = 7/8$. So every coset partition of $\mathbb{Z}_8$ repeats an index. Garonzi and Margolis show that $\mathcal{J}(S) < 2$ for every finite simple group $S$, so the same holds for every simple group.

The next class to consider is the almost simple groups. A group is *simple* if its only normal subgroups are the trivial subgroup and the whole group. The smallest nonabelian simple group is $A_5$, the even permutations of five objects, with 60 elements. A group $G$ is *almost simple* if $S \leq G \leq \operatorname{Aut}(S)$ for a nonabelian simple group $S$, its *socle*. In words, $G$ is $S$ together with some symmetries of $S$ that do not come from inside it. For example $S_5$, all 120 permutations of five objects, is almost simple with socle $A_5$. The quotient $G/S$ is always small compared with $S$; for $S_5$ it has two elements.

The count over the whole group does not work for this class: Garonzi and Margolis observe that $\mathcal{J}$ is unbounded on the almost simple groups [11, Remark 5.1]. In this paper we settle the class by a different count.

**Theorem 1.1.** *Every finite almost simple group satisfies the Herzog–Schönheim conjecture.*

*Dependence on an unrefereed result.* For one family of groups the proof of Theorem 1.1 uses Menon’s theorem that every finite solvable group satisfies the conjecture [23]. That theorem is a preprint, with a formal proof in Lean, and has not yet been refereed. We compiled the Lean proof ourselves (the author’s repository at commit `d701dec`) and found no unproved steps and no axioms beyond Lean’s three standard ones. A statement of the theorem that we wrote ourselves, in the form used here, follows from it. The theorem is used only when the socle is $S \cong P\Omega_8^+(p^f)$ with $p$ odd and $f \geq 60$, and $G/S$ is neither supersolvable nor of order below 1440 (Remark 5.3). Without Menon’s theorem, our proof establishes Theorem 1.1 for every other almost simple group. All other results of this paper, including Theorem 6.2, are independent of it.

The proof makes the count inside a coset of a normal subgroup instead of in the whole group. Let $N$ be a normal subgroup of $G$, and write $\kappa(Q) = |\operatorname{Ind}(Q)|$ for the number of indices of a group $Q$. We show that if $G/N$ satisfies the conjecture and

$$\kappa(G/N) \cdot (\mathcal{J}(N) - 1) < 1, \tag{1}$$

then $G$ satisfies the conjecture. We call this *criterion* (1); it is proved as Theorem 3.1.

Here is why this works. We show it on a small example and then say what holds in general. Let $G = \mathbb{Z}_6$ and $N = \{0, 2, 4\}$.

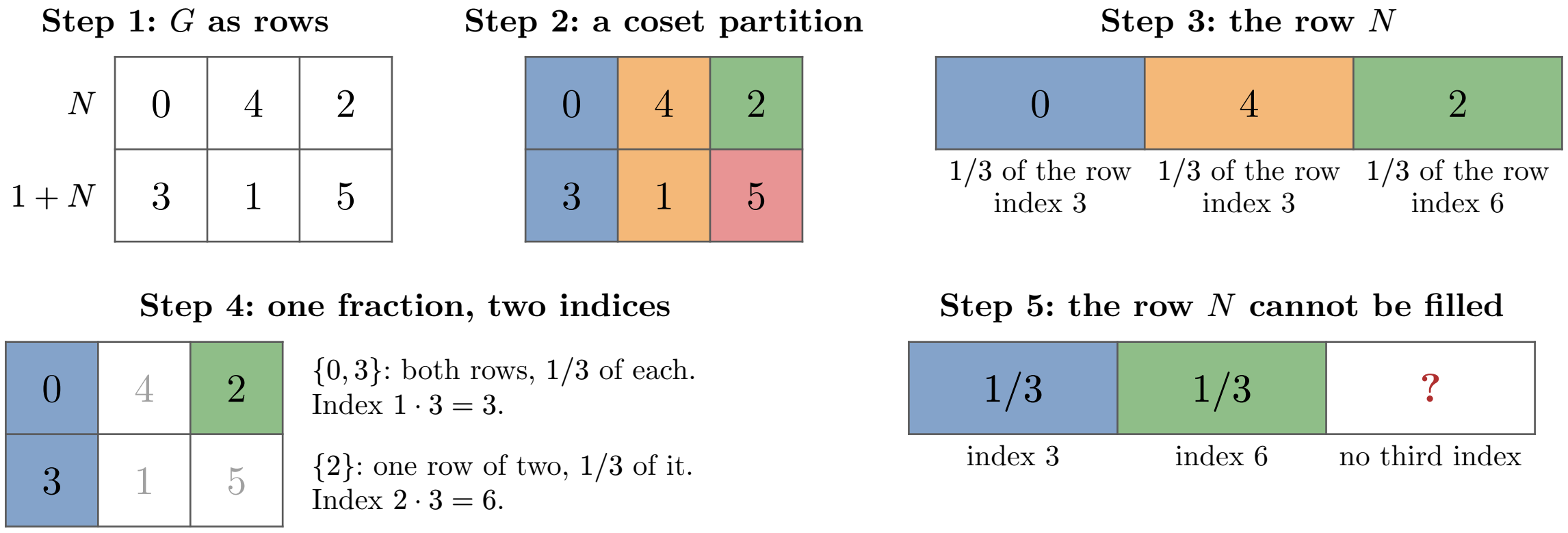

*Step 1. Draw $G$ as rows.* There is one row for each coset of $N$. Here there are two rows, $N$ and $1 + N$, with three elements each. The rows are the elements of $G/N$.

*Step 2. Draw a coset partition on the rows.* The one shown is $\{0, 3\}$, $\{1, 4\}$, $\{2\}$, $\{5\}$. The first two are cosets of the subgroup $\{0, 3\}$, of index 3. The last two are single elements, of index 6.

*Step 3. Look at one coset of $N$.* Take the row $N$. Each coset of the partition that meets it covers one third of it. In general, a coset of the partition covers a fraction $1/\ell$ of every row that it meets, and $\ell$ is the index of a subgroup of $N$. The fractions in one row add up to 1. So the count of Garonzi and Margolis can be repeated inside the row, with $N$ in place of $G$.

*Step 4. Count how often a fraction can be used.* This is the one difference from the count in the whole group. Inside a row the same fraction can be used by cosets of different index. In the row $N$, $\{0, 3\}$ and $\{2\}$ each cover one third, and their indices are 3 and 6.

The reason is that the index of a coset is a product $h \cdot \ell$. Here $1/\ell$ is the fraction it covers of each row it meets, and $1/h$ is the fraction of the rows that it meets. For $\{0, 3\}$ this is $1 \cdot 3 = 3$, and for $\{2\}$ it is $2 \cdot 3 = 6$.

The number $h$ is always a subgroup index of $G/N$, so $h$ can take $\kappa(G/N)$ different values. Now suppose that the cosets of the partition all have different indices $h\ell$. Two of them that cover the same fraction $1/\ell$ of a row then have different values of $h$, so a fraction $1/\ell$ can be used in a row at most $\kappa(G/N)$ times, once for each value of $h$. In our example $\mathrm{Ind}(G/N) = \{1, 2\}$, so $\kappa(G/N) = 2$ and each fraction can be used at most twice.

*Step 5. Compare with what the row needs.* The fractions that $N$ offers total $\mathcal{J}(N) - 1$, and each can be used at most $\kappa(G/N)$ times. If the product of these two numbers is below 1, a row cannot be filled by cosets of different index. That is inequality (1). Here $N$ offers only the fraction $1/3$, so the product is $2 \cdot 1/3 = 2/3$. The row $N$ needs three thirds and can get at most two from cosets of different index, and indeed $\{0, 3\}$ and $\{1, 4\}$ have the same index.

One case is left: no row is shared between two cosets. Then the partition is a coset partition of $G/N$ in disguise, and this is where the conjecture for $G/N$ is used.

Compare this with the count of Garonzi and Margolis over the whole group [11]. There a coset partition with distinct indices needs $\mathcal{J}(G) - 1 \geq 1$, and for $\mathbb{Z}_6$ this holds, since $\mathcal{J}(\mathbb{Z}_6) - 1 = \frac{1}{2} + \frac{1}{3} + \frac{1}{6} = 1$. So the count over the whole group cannot rule out a coset partition of $\mathbb{Z}_6$ with the distinct indices 2, 3 and 6. The count inside the row $N$ can, because there the bound is $\kappa(G/N) \cdot (\mathcal{J}(N) - 1) = 2/3$, which is below 1.

When $N = S$ is a large simple group, the second factor is small. The quotient $G/S$ is a small group, so the first factor is small as well. The product is then below 1, although $\mathcal{J}(G) - 1$ is not.

We also use a stronger form of the criterion, the *averaged criterion* of Section 4. Criterion (1) allows every fraction $1/\ell$ the full $\kappa(G/N)$ times (the number of indices of $G/N$), as if cosets with every value of $h$ met the cut row. The averaged criterion looks at several rows at once instead of one, and counts each coset of the partition only for the share of those rows that it meets. Its inequality therefore holds for more groups. For the groups $G/N$ we need it for, it amounts to replacing $\kappa(G/N)$ in (1) by $\mathcal{J}(G/N)$: the number of indices of $G/N$ is replaced by the sum of their reciprocals.

Menon's proof for solvable groups also looks at how a coset partition meets the cosets of a normal subgroup [23]. Criterion (1) needs only a bound on $\mathcal{J}(N)$, and this is why it can be used when $N$ is simple.

For an almost simple group $G$ with socle $S$ we take $N = S$, and the two criteria are used as follows.

- If $|S| > 10^7$, then criterion (1) applies. This is proved in Section 7 from the classification of finite simple groups [2] and the bounds of Garonzi and Margolis on the maximal subgroups of simple groups.
- If $|S| \leq 10^7$, there are 251 groups $G$. For each we computed the left side of (1) exactly. It is below 1 for all but six groups: $S_5$, $\mathrm{PGL}(2, 7)$, $S_6$, $\mathrm{PGL}(2, 9)$, $M_{10}$ and $\mathrm{Aut}(A_6)$.
- These six groups are settled by the averaged criterion (Lemma 4.2).

Both criteria need the conjecture for the quotient $G/S$. This quotient is a subgroup of $\mathrm{Out}(S)$, which is solvable. When $G/S$ is supersolvable or has order below 1440, the conjecture for it is one of the published results above.

When it is neither, we rely on Menon's preprint [23], as described after Theorem 1.1. This can happen only for $S \cong P\Omega_8^+(p^f)$ with $p$ odd and $f \geq 60$ (Remark 5.3).

The proof treats small and large socles differently, because it has two methods and each works at one end only. The first method uses the published bounds on maximal subgroups. These bounds are asymptotic: they work for large groups and are too weak for small ones. The second method is a complete search. For a small group a computer can find every subgroup index, and with it the exact value of $\mathcal{J}(S)$.

We divide the two at order $10^7$. Any cutoff at which both methods succeed would do. Below $10^7$ there are 97 simple groups, and the search is done for each of them (Computations 1 and 2).

Above $10^7$ the bounds give the inequality (1) for every simple group except 18. For most groups this follows from inequalities proved in Section 7, and for finitely many from the evaluation of an explicit formula (Computation 3). For the 18 exceptions we bound $\mathcal{J}(S)$ in GAP from their maximal subgroups (Computation 4). These computations are part of the proof.

The proof depends on the computer for fewer groups than this suggests. Of the 97 small groups, 70 are groups $L_2(q)$, and for these we give a second proof by hand, from Dickson's list of maximal subgroups (Section 7.7). So the theorem rests on a computer search for 27 simple groups of order at most $10^7$, for the five sporadic groups $M_{23}$, $M_{24}$, $J_3$, $\mathrm{HS}$ and $\mathrm{McL}$ (Computation 1), and for 18 larger ones.

The diagram shows how the parts of the proof fit together, and which groups each part covers. Every box is proved, the blue ones by hand and the orange ones by computation.

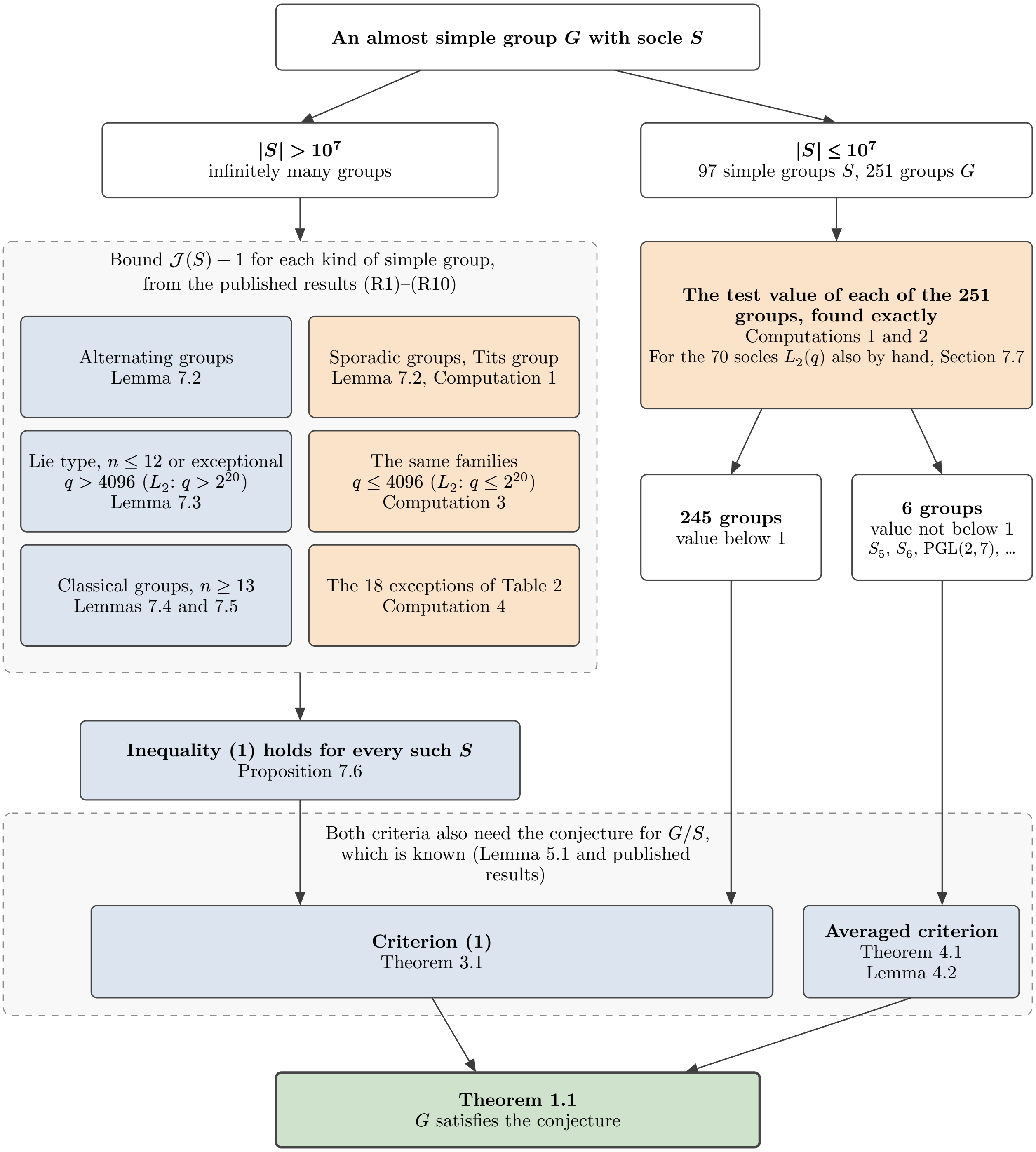

**Notation.** We write $C_n$, $D_{2n}$, $S_n$ and $A_n$ for the cyclic, dihedral, symmetric and alternating groups, and use ATLAS names for the simple groups [8], so that $L_n(q)$, $U_n(q)$, $S_n(q)$ and $O_n^{\varepsilon}(q)$ are the simple linear, unitary, symplectic and orthogonal groups of dimension $n$. The symbol $S_n$ without an argument is always the symmetric group. The sporadic groups are written in roman type, for example HS for the Higman–Sims group, and $\mathbb{B}$ and $\mathbb{M}$ are the Baby Monster and the Monster.

# 2 Preliminaries

We write $H \le K$ for a subgroup, $\mathrm{Ind}(K) = \{[K : H] : H \le K\}$, which contains 1, and $\kappa(K) = |\,\mathrm{Ind}(K)|$ for the number of indices of $K$.

**Lemma 2.1 ([11, Lemma 2.1]).** *If $\mathcal{J}(G) < 2$, then $G$ satisfies the conjecture.*

*Proof.* In a coset partition with distinct indices $d_i$ we have $\sum 1/d_i = 1$, and the $d_i$ are distinct elements of $\mathrm{Ind}(G) \setminus \{1\}$, so $1 \le \mathcal{J}(G) - 1$. ■

**Example 4** ($A_5$)**.** The subgroups of $A_5$ have orders 1, 2, 3, 4, 5, 6, 10, 12 and 60. It has no subgroup of order 15, 20 or 30, so the indices 4, 3 and 2 do not occur, and $\mathrm{Ind}(A_5) = \{60, 30, 20, 15, 12, 10, 6, 5, 1\}$. So

$$\mathcal{J}(A_5) - 1 = \frac{1}{5} + \frac{1}{6} + \frac{1}{10} + \frac{1}{12} + \frac{1}{15} + \frac{1}{20} + \frac{1}{30} + \frac{1}{60} = \frac{43}{60}.$$

In the bar below, the whole bar is the group and the blocks are these eight fractions. Using every available index once covers only $43/60$ of the group, so $A_5$ satisfies the conjecture.

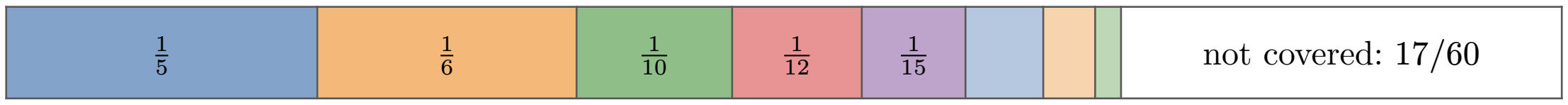

Lemma 2.1 only counts sizes. For $S_3$ the count gives $\mathcal{J}(S_3) - 1 = \frac{1}{2} + \frac{1}{3} + \frac{1}{6} = 1$, which is not below 1, and the lemma says nothing, although $S_3$ satisfies the conjecture (Example 2). For almost simple groups $\mathcal{J}(G) - 1$ is often above 1. The rest of the paper replaces this count over the whole group by a count inside one coset of a normal subgroup.

It helps to draw $G$ as rows, one row for each coset of a normal subgroup $N$. The next lemma says that if every coset of a partition is made of whole rows, then collapsing each row to a point turns it into a coset partition of the smaller group $G/N$, with the same indices.

**Lemma 2.2 ([19]).** *Let $N$ be a normal subgroup of $G$, and let $g_1H_1, ..., g_kH_k$ be a coset partition of $G$ in which every $H_i$ contains $N$. Then the images $g_iH_i/N$ form a coset partition of $G/N$, and $[G/N : H_i/N] = [G : H_i]$.*

*Proof.* Each $g_iH_i$ is a union of cosets of $N$, and its image is the coset $(g_iN)(H_i/N)$. Two of the $g_iH_i$ share no coset of $N$, and every coset of $N$ lies in one of them. ■

Fix a normal subgroup $N$ of $G$ and put $Q = G/N$. Let $g_1H_1, ..., g_kH_k$ be a coset partition of $G$. For each $i$ put

$$h_i = [G : H_iN] \quad \text{and} \quad \ell_i = [N : H_i \cap N].$$

These two numbers describe how the coset $g_iH_i$ sits on the rows. It meets the fraction $1/h_i$ of the rows, and it covers the fraction $1/\ell_i$ of each row that it meets. If $\ell_i = 1$, the coset is made of whole rows.

We say that a row is *cut* by the partition if it does not lie inside a single coset of the partition, that is, if at least two of the $g_iH_i$ meet it. Each of these has $\ell_i \ge 2$.

In the example of the introduction, $G = \mathbb{Z}_6$ and $N = \{0, 2, 4\}$. The coset $\{0, 3\}$ meets both rows and covers a third of each, so $h = 1$ and $\ell = 3$. The coset $\{2\}$ lies in one row and covers a third of it, so $h = 2$ and $\ell = 3$. Their indices are $1 \cdot 3 = 3$ and $2 \cdot 3 = 6$, as part (c) of the next lemma says. Both rows are cut, and in the row $N$ the three cosets each cover a third, so $\frac{1}{3} + \frac{1}{3} + \frac{1}{3} = 1$, which is part (d). The two cosets cover the same fraction of the row but have different indices. This is the situation that Theorem 3.1 has to control.

**Lemma 2.3 (after [23, Definition 3.1, Remark 7.2]).**

*(a) Each nonempty intersection $g_iH_i \cap xN$ is a left coset of $H_i \cap N$, with $|N|/\ell_i$ elements.*

*(b) The cosets of $N$ that meet $g_iH_i$ form a left coset $X_i$ of the subgroup $H_iN/N$ of $Q$, which has index $h_i$. So $h_i \in \mathrm{Ind}(Q)$ and $\ell_i \in \mathrm{Ind}(N)$.*

*(c) $[G : H_i] = h_i\ell_i$.*

*(d) For each coset $xN$, the sum of $1/\ell_i$ over the $i$ with $g_iH_i \cap xN$ nonempty is 1.*

*Proof.* (a) If $y \in g_iH_i \cap xN$, then $g_iH_i = yH_i$ and $xN = yN$, so the intersection is $yH_i \cap yN = y(H_i \cap N)$. (b) The image of $g_iH_i$ in $Q$ is $(g_iN)(H_iN/N)$, and $[Q : H_iN/N] = [G : H_iN]$. (c) $[H_iN : H_i] = [N : H_i \cap N]$. (d) The nonempty intersections $g_iH_i \cap xN$ are disjoint, fill $xN$, and have $|N|/\ell_i$ elements each by (a). ■

# 3 The Extension Theorem

The proof repeats the count of Lemma 2.1 inside one cut row. The difference is that a fraction $1/\ell$ can now be used more than once, once for each value of $h$.

**Theorem 3.1.** *Let $N$ be a normal subgroup of $G$. If $G/N$ satisfies the conjecture and $\kappa(G/N) \cdot (\mathcal{J}(N) - 1) < 1$, then $G$ satisfies the conjecture.*

*Proof.* Let $g_1H_1, ..., g_kH_k$ be a coset partition of $G$ with distinct indices, in the notation of Section 2.

If every coset of $N$ lies in a single $g_iH_i$, then every $g_iH_i$ is a union of cosets of $N$, so $\ell_i = 1$ and $N \leq H_i$ for every $i$. By Lemma 2.2 the images form a coset partition of $G/N$ with the same distinct indices, which is impossible because $G/N$ satisfies the conjecture.

Otherwise some coset $xN$ meets at least two of the $g_iH_i$. Let $I$ be the set of $i$ with $g_iH_i \cap xN$ nonempty. For $i \in I$ the intersection is a proper subset of $xN$, so $\ell_i \geq 2$, and $\sum_{i \in I} 1/\ell_i = 1$ by Lemma 2.3(d). If two elements of $I$ have the same $\ell$, they have different $h$, because their indices $h\ell$ differ. Each such $h$ lies in $\mathrm{Ind}(G/N)$. So a value $\ell$ occurs for at most $\kappa(G/N)$ elements of $I$, and

$$1 = \sum_{i \in I} \frac{1}{\ell_i} \leq \kappa(G/N) \sum_{\ell \in \mathrm{Ind}(N),\, \ell > 1} \frac{1}{\ell} = \kappa(G/N) \cdot (\mathcal{J}(N) - 1),$$

which contradicts the hypothesis. ■

We call $\kappa(G/N) \cdot (\mathcal{J}(N) - 1)$ the *test value* of the pair $(G, N)$. Theorem 3.1 says that $G$ satisfies the conjecture if $G/N$ does and the test value is below 1.

**Example 5** ($S_3 \times C_5$)**.** Take $N = C_5$, so that $G/N \cong S_3$, which satisfies the conjecture. Here $\mathrm{Ind}(S_3) = \{1, 2, 3, 6\}$ and $\mathcal{J}(C_5) - 1 = 1/5$, so the test value is $4 \cdot \frac{1}{5} = \frac{4}{5} < 1$, and $G$ satisfies the conjecture. The picture shows a coset partition of this group. Its six rows are labelled by the elements of $S_3$, as in Example 2, and its five columns by the elements of $C_5 = \{1, c, c^2, c^3, c^4\}$.

<table>
<tr><th>row</th><th>$1$</th><th>$c$</th><th>$c^2$</th><th>$c^3$</th><th>$c^4$</th></tr>
<tr><td>$e$</td><td colspan="5" rowspan="3">one coset: three whole rows</td></tr>
<tr><td>$r$</td></tr>
<tr><td>$r^2$</td></tr>
<tr><td>$s$</td><td></td><td></td><td></td><td></td><td></td></tr>
<tr><td>$rs$</td><td></td><td></td><td></td><td></td><td></td></tr>
<tr><td>$r^2s$</td><td></td><td></td><td></td><td></td><td></td></tr>
</table>

The blue coset is three whole rows ($\ell = 1$, index 2). The three other rows are cut, each into five single points, by five cosets, one of each color, that all have $h = 2$ and $\ell = 5$, hence the same index 10. The theorem says that some repetition of this kind cannot be avoided.

**Example 6** (the test value)**.** The examples so far are small groups chosen to show how the count works. This is the first almost simple group, and it shows the usual case, in which the test value is well below 1. Let $S = L_2(8)$, of order 504, and let $G$ be $S$ extended by the automorphism of order 3 that comes from the field with 8 elements, so that $|G| = 1512$ and $G/S \cong C_3$. The quotient $C_3$ is cyclic, so it satisfies the conjecture, and $\mathrm{Ind}(C_3) = \{1, 3\}$, so $\kappa(G/S) = 2$. Computation 1 gives $\mathcal{J}(L_2(8)) - 1 = 16/63$. The test value is therefore $2 \cdot \frac{16}{63} = \frac{32}{63} < 1$, and Theorem 3.1 shows that $G$ satisfies the conjecture. We used only the subgroup indices of $S$ and of $C_3$. We needed neither the conjecture for $S$ nor the subgroups of $G$ itself. Of the 251 almost simple groups whose socle has order at most $10^7$, all but six have a test value below 1 (Computation 2). Section 4 gives a stronger criterion that settles those six.

**Remark 3.2.** (1) With $N = G$ the theorem is Lemma 2.1. (2) The proof does not use the conjecture for $N$. (3) Garonzi and Margolis prove $\mathcal{J}(G) \le \mathcal{J}(N)\mathcal{J}(G/N)$ [11, Lemma 2.1(2)], which with Lemma 2.1 gives the conjecture for $G$ when $\mathcal{J}(N)\mathcal{J}(G/N) < 2$. Since $\mathcal{J}(N) > 1$, this needs $\mathcal{J}(G/N) < 2$, which already fails for $G/N = C_6$, where $\mathcal{J}(C_6) = 2$. Theorem 3.1 puts no condition on $\mathcal{J}(G/N)$. It applies whenever $\mathcal{J}(N) - 1 < 1/\kappa(G/N)$.

# 4 Averaging over a coset of the quotient

Theorem 3.1 looks at a single cut row and asks whether its fractions can add up to 1. It allows each fraction $1/\ell$ once for every value of $h$, as if cosets with all the different values of $h$ met that row. In one row this can happen. But a coset partition has to fill every row, not just one, and it cannot put cosets with every value of $h$ into every row. A coset $gH$ with $[G : HN] = h$ meets only the fraction $1/h$ of the rows, half of them if $h = 2$ and a third if $h = 3$. So a count over many rows at once can rule out partitions that the count in one row allows.

Theorem 4.1 uses this by taking an average over several cut rows. The rows are those met by one coset $g_jH_j$ of the partition with $\ell_j \ge 2$, chosen so that $h_j$ is as small as possible. Write $x = h_j$. In the average, a coset with a larger $h$ counts only for the share of those rows that it meets, and this share is at most $\gcd(x, h)/h$.

So the factor $\kappa(Q)$ of Theorem 3.1, which counts each $h$ as 1, is replaced by a sum of these shares. For a finite group $Q$ put

$$\Lambda(Q) = \max_{x \in \operatorname{Ind}(Q)} \sum_{h \in \operatorname{Ind}(Q),\, h \geq x} \frac{\gcd(x, h)}{h}.$$

The maximum is over the possible values of $x$. Every term is at most 1, so $\Lambda(Q) \leq \kappa(Q)$. The sum for $x = 1$ is $\sum_{h \in \operatorname{Ind}(Q)} 1/h = \mathcal{J}(Q)$, so $\mathcal{J}(Q) \leq \Lambda(Q)$.

For every quotient to which we apply Theorem 4.1 below, namely $C_2$, $C_2 \times C_2$ and the groups of prime-power order (Lemma 6.1), the maximum is attained at $x = 1$, so $\Lambda(Q) = \mathcal{J}(Q)$. For these the averaged criterion reads

$$\mathcal{J}(Q) \cdot (\mathcal{J}(N) - 1) < 1:$$

the number of indices $\kappa(Q)$ in Theorem 3.1 is replaced by the sum of their reciprocals. It is also easier to satisfy than the condition $\mathcal{J}(N)\mathcal{J}(Q) < 2$ of Remark 3.2, which can be written $\mathcal{J}(Q) \cdot (\mathcal{J}(N) - 1) < 2 - \mathcal{J}(Q)$, where $2 - \mathcal{J}(Q) < 1$. In general $\Lambda(Q)$ can be larger than $\mathcal{J}(Q)$, for example $\Lambda(C_{24}) = 8/3$ while $\mathcal{J}(C_{24}) = 5/2$.

**Example 7** ($\Lambda(C_2)$ and $S_6$)**.** Let $G = S_6$ and $N = A_6$, so there are two rows and $\operatorname{Ind}(Q) = \{1, 2\}$. Suppose the chosen coset has $x = 1$, so it meets both rows. A coset with $h = 1$ meets both rows and counts fully. A coset with $h = 2$ lies in one of the two rows and counts half:

| | **row $A_6$** | **other row** |
|---|---|---|
| $h = 1$ | covers $1/\ell$ of each row: counts 1 | |
| $h = 2$ | counts 1/2 | |
| $h = 2$ | | counts 1/2 |

The sum is $1 + \frac{1}{2} = \frac{3}{2}$. If $x = 2$, no coset with $\ell \geq 2$ has $h = 1$, and the sum is 1. So $\Lambda(C_2) = 3/2 = \mathcal{J}(C_2)$. With $\mathcal{J}(A_6) - 1 = 11/20$, Theorem 3.1 gives $2 \cdot \frac{11}{20} = \frac{22}{20} > 1$ and does not apply, while Theorem 4.1 gives $\frac{3}{2} \cdot \frac{11}{20} = \frac{33}{40} < 1$.

**Theorem 4.1.** *Let $N$ be a normal subgroup of $G$ and $Q = G/N$. If $Q$ satisfies the conjecture and $(\mathcal{J}(N) - 1)\Lambda(Q) < 1$, then $G$ satisfies the conjecture. More sharply, it suffices that $Q$ satisfies the conjecture and that for every $x \in \operatorname{Ind}(Q)$*

$$\sum_{d \in P_x} w_x(d) < 1, \tag{2}$$

*where $P_x$ is the set of products $h\ell$ with $h \in \operatorname{Ind}(Q)$, $h \geq x$, $\ell \in \operatorname{Ind}(N)$, $\ell > 1$, and $w_x(d)$ is the largest value of $\gcd(x, h)/(h\ell)$ over the ways of writing $d = h\ell$ in this form.*

*Proof.* Let $g_1H_1, ..., g_kH_k$ be a coset partition of $G$ with distinct indices $d_i$. By Lemma 2.3(b), the set $X_i \subseteq Q$ of cosets of $N$ met by $g_iH_i$ is a left coset of a subgroup $Q_i$ of index $h_i$ in $Q$.

If $\ell_i = 1$ for every $i$, then every $H_i$ contains $N$, and Lemma 2.2 gives a coset partition of $Q$ with distinct indices, a contradiction.

Otherwise let $j$ be an index with $\ell_j \geq 2$ for which $h_j$ is as small as possible, and put $x = h_j$. Each $y \in X_j$ is a coset of $N$ that meets $g_jH_j$ in a proper subset, so no $g_iH_i$ with $\ell_i = 1$ meets it. By Lemma 2.3(d), $\sum_{i: y \in X_i} 1/\ell_i = 1$ for each $y \in X_j$, and every $i$ in this sum has $\ell_i \geq 2$, hence $h_i \geq x$. Summing over $y \in X_j$ and dividing by $|X_j|$,

$$1 = \sum_{i:\ell_i \geq 2} \frac{|X_i \cap X_j|}{|X_j|} \cdot \frac{1}{\ell_i}. \tag{3}$$

The set $X_i \cap X_j$ is empty or a left coset of $Q_i \cap Q_j$. The order of $Q_i \cap Q_j$ divides $|Q|/h_i$ and $|Q|/x$, so it divides their greatest common divisor $|Q|/\operatorname{lcm}(h_i, x)$. Hence

$$\frac{|X_i \cap X_j|}{|X_j|} \leq \frac{x}{\operatorname{lcm}(x, h_i)} = \frac{\gcd(x, h_i)}{h_i}.$$

So the $i$-th term of (3) is at most $\gcd(x, h_i)/(h_i \ell_i) \leq w_x(d_i)$, and $d_i \in P_x$. The $d_i$ are distinct, so $1 \leq \sum_{d \in P_x} w_x(d)$, which contradicts (2).

It remains to deduce the first statement from the second. For each $d \in P_x$ the number $w_x(d)$ is equal to $\gcd(x, h)/(h\ell)$ for some pair $(h, \ell)$ with $h\ell = d$, and different $d$ have different pairs. So

$$\sum_{d \in P_x} w_x(d) \leq \sum_{h \in \operatorname{Ind}(Q),\, h \geq x} \sum_{\ell \in \operatorname{Ind}(N),\, \ell > 1} \frac{\gcd(x, h)}{h\ell} = (\mathcal{J}(N) - 1) \sum_{h \in \operatorname{Ind}(Q),\, h \geq x} \frac{\gcd(x, h)}{h} \leq (\mathcal{J}(N) - 1)\Lambda(Q).$$

■

The sharper condition (2) uses that the indices $d = h\ell$ are distinct, while two pairs $(h, \ell)$ can give the same $d$. With $Q = C_2$, for example, the index 10 is $1 \cdot 10$ and also $2 \cdot 5$. Only one coset can have index 10, so it is counted once, with the larger of its two possible weights. For $S_5$ the first condition of Theorem 4.1 gives $\frac{3}{2} \cdot \frac{43}{60} = \frac{129}{120} > 1$, and the sharper one gives $95/120$, because the indices 10, 20, 30 and 60 each arise in two ways.

The next lemma settles the six almost simple groups whose test value is not below 1 (Computation 2).

**Lemma 4.2.** *The groups $S_5$, $\operatorname{PGL}(2, 7)$, $S_6$, $\operatorname{PGL}(2, 9)$, $M_{10}$ and $\operatorname{Aut}(A_6)$ satisfy the conjecture.*

*Proof.* We have

$$\begin{aligned}
\operatorname{Ind}(A_5) &= \{1, 5, 6, 10, 12, 15, 20, 30, 60\}, \\
\operatorname{Ind}(L_2(7)) &= \{1, 7, 8, 14, 21, 24, 28, 42, 56, 84, 168\}, \\
\operatorname{Ind}(A_6) &= \{1, 6, 10, 15, 20, 30, 36, 40, 45, 60, 72, 90, 120, 180, 360\},
\end{aligned}$$

so $\mathcal{J}(A_5) - 1 = 43/60$, $\mathcal{J}(L_2(7)) - 1 = 11/21$ and $\mathcal{J}(A_6) - 1 = 11/20$. The quotients below are abelian, so they satisfy the conjecture [3].

$S_6$, $\operatorname{PGL}(2, 9)$ *and* $M_{10}$, with $N = A_6$ and $Q = C_2$. Here $\Lambda(C_2) = 3/2$ and $(3/2)(11/20) = 33/40 < 1$.

$\operatorname{PGL}(2, 7)$, with $N = L_2(7)$ and $Q = C_2$. Here $(3/2)(11/21) = 11/14 < 1$.

$\operatorname{Aut}(A_6)$, with $N = A_6$ and $Q = C_2 \times C_2$. Here $\operatorname{Ind}(Q) = \{1, 2, 4\}$, the three sums in $\Lambda(Q)$ are $7/4$, $3/2$ and $1$, so $\Lambda(Q) = \mathcal{J}(Q) = 7/4$, and $(7/4)(11/20) = 77/80 < 1$.

$S_5$, with $N = A_5$ and $Q = C_2$. We use (2). For $x = 1$,

$$P_1 = \{\ell, 2\ell : \ell \in \operatorname{Ind}(A_5), \ell > 1\} = \{5, 6, 10, 12, 15, 20, 24, 30, 40, 60, 120\}$$

and $w_1(d) = 1/d$, with sum 95/120. For $x = 2$ only $h = 2$ occurs, $w_2(2\ell) = 1/\ell$, and the sum is $\mathcal{J}(A_5) - 1 = 43/60$. ■

## 5 Almost simple groups

This section proves Theorem 1.1. Theorem 3.1 settles an almost simple group $G$ with socle $S$ when $G/S$ satisfies the conjecture and the test value $\kappa(G/S) \cdot (\mathcal{J}(S) - 1)$ is below 1. Proposition 5.2 below says that the test value is below 1 for every almost simple group except the six of Lemma 4.2. Its proof uses bounds on simple groups, which we prove in Section 7. The one point left is the conjecture for the quotient $G/S$.

Let $S$ be a nonabelian finite simple group. By the classification of finite simple groups [2], $S$ is an alternating group $A_n$, a group of Lie type, or one of the 26 sporadic groups. A group of Lie type is called *classical* if it is $L_n(q)$, $U_n(q)$, $S_n(q)$ or $O_n^{\varepsilon}(q)$, and *exceptional* otherwise. We treat the Tits group ${}^2F_4(2)'$ together with the sporadic groups.

Most simple groups are of Lie type. These are groups of matrices over a finite field. A field with $q$ elements exists exactly when $q$ is a power of a prime, and we always write $q = p^f$ with $p$ prime. For example $L_n(q)$ consists of the $n \times n$ matrices of determinant 1 over the field with $q$ elements, with the scalar matrices identified with the identity. The group $L_2(q)$ has $q(q^2 - 1)/\gcd(2, q - 1)$ elements: 60 for $q = 4$ or 5, 168 for $q = 7$, and about ten million for $q = 271$.

Let $G$ be almost simple with socle $S$, so that $G/S$ is isomorphic to a subgroup of $\mathrm{Out}(S)$.

We first recall what $\mathrm{Out}(S)$ is. The automorphisms of the form $x \mapsto gxg^{-1}$ with $g \in S$ make a copy of $S$ inside $\mathrm{Aut}(S)$, and $\mathrm{Out}(S) = \mathrm{Aut}(S)/S$. For example, $\mathrm{Out}(A_5)$ has order 2, and the only almost simple groups with socle $A_5$ are $A_5$ and $S_5$. A larger example is $\mathrm{Out}(A_6) \cong C_2 \times C_2$. Its three subgroups of order 2 give $S_6$, $\mathrm{PGL}(2, 9)$ and $M_{10}$, and the whole of it gives $\mathrm{Aut}(A_6)$.

Theorems 3.1 and 4.1 pass the conjecture from $G/S$ up to $G$, so we must know it for $G/S$. Two classes of groups matter here. A group is *solvable* if it can be built in layers that are abelian. It is *supersolvable* if the layers can be taken cyclic and normal in the whole group. The conjecture is published for supersolvable groups, so the next lemma asks when $\mathrm{Out}(S)$ is supersolvable.

For a group of Lie type, $\mathrm{Out}(S)$ is built from three kinds of automorphism. A *diagonal* automorphism is conjugation by a matrix of another determinant. A *field* automorphism applies an automorphism of the field to every matrix entry, and these form a cyclic group of order $f$. A *graph* automorphism is one such as inverse transpose.

The proof of the lemma stacks these three layers and checks that each is cyclic. The one exception is $P\Omega_8^+(q)$ with $q$ odd. There the diagonal and graph automorphisms together form $S_4$, which is solvable but not supersolvable.

**Lemma 5.1.** *Let $S$ be a nonabelian finite simple group. Then $\mathrm{Out}(S)$ is solvable. It is supersolvable unless $S \cong P\Omega_8^+(q)$ with $q$ odd.*

*Proof.* For alternating groups $\mathrm{Out}(S)$ is $C_2$, or $C_2 \times C_2$ for $A_6$. For sporadic groups and the Tits group it has order at most 2 [8]. For the Suzuki and Ree groups it is cyclic, generated by field automorphisms [30, §§4.2.4, 4.5.3, 4.9.4]. For the other groups of Lie type, Steinberg [27, 3.2–3.6] gives a normal series $1 \leq \Delta \leq \Delta\Phi \leq \mathrm{Out}(S)$ in which $\Delta$ (the diagonal automorphisms) is abelian, $\Delta\Phi/\Delta$ (the field automorphisms) is cyclic, and $\mathrm{Out}(S)/\Delta\Phi$ (the graph automorphisms) has order at most 2, except that it is $S_3$ for $P\Omega_8^+(q)$. So $\mathrm{Out}(S)$ is solvable. The group $\Delta$ is cyclic except for the orthogonal groups $P\Omega_{2l}^+(q)$ with $l$ even and $q$ odd, where it is $C_2 \times C_2$.

If $\Delta$ is cyclic and $|\mathrm{Out}(S)/\Delta\Phi| \leq 2$, every subgroup of $\Delta$ is normal in $\mathrm{Out}(S)$, and $\mathrm{Out}(S)/\Delta$ has a cyclic normal subgroup of index at most 2. This gives a normal series of $\mathrm{Out}(S)$ with cyclic factors.

Let $S = P\Omega_{2l}^+(q)$ with $l \geq 6$ even and $q = p^f$ odd, so that $\Delta \cong C_2 \times C_2$. The field automorphism $\varphi$ with $x_r(k)^\varphi = x_r(k^p)$ conjugates the diagonal automorphism $h$ of [27, 3.1] to the one given by $r \mapsto h(r)^p$, which is $h \cdot h^{p-1}$. Since $\Delta$ has exponent 2 and $p - 1$ is even, $h^{p-1}$ is inner, so the field automorphisms centralize $\Delta$. A graph automorphism has order at most 2 modulo $\Delta\Phi$. So the image of $\mathrm{Out}(S)$ in $\mathrm{Aut}(\Delta) \cong S_3$ has order at most 2, and it fixes an element of order 2 of $\Delta$, which generates a normal subgroup $Z$ of $\mathrm{Out}(S)$. The series $1 \leq Z \leq \Delta \leq \Delta\Phi \leq \mathrm{Out}(S)$, refined between $\Delta$ and $\Delta\Phi$ by the subgroups of the cyclic group $\Delta\Phi/\Delta$, is a normal series with cyclic factors. For $P\Omega_8^+(q)$ with $q$ even, $\Delta = 1$ and $\mathrm{Out}(S) \cong S_3 \times C_f$, which is supersolvable. ■

**Proposition 5.2.** *Let $G$ be almost simple with socle $S$, other than the six groups of Lemma 4.2. Then the test value of $(G, S)$ is below 1.*

*Proof.* If $|S| \leq 10^7$, this is Computation 2. If $|S| > 10^7$, the test value is at most $\mu(S)(\mathcal{J}(S) - 1)$ by (4), where $\mu(S)$ is the largest number of indices of a subgroup of $\mathrm{Out}(S)$, and this is below 1 by Proposition 7.6. ■

*Proof* (of Theorem 1.1). Let $G$ be almost simple with socle $S$. If $G$ is one of the six groups of Lemma 4.2, that lemma applies. Otherwise let $Q = G/S$, which is isomorphic to a subgroup of $\mathrm{Out}(S)$ and so is solvable by Lemma 5.1. Subgroups of supersolvable groups are supersolvable. If $Q$ is supersolvable, it satisfies the conjecture by Berger, Felzenbaum and Fraenkel [4]. If $|Q| < 1440$, it satisfies the conjecture by Margolis and Schnabel [21]. In the remaining case it satisfies the conjecture by Menon's theorem for solvable groups [23]. The test value of $(G, S)$ is below 1 by Proposition 5.2, so $G$ satisfies the conjecture by Theorem 3.1. ■

**Remark 5.3.** Menon's theorem is used in the proof above only when $Q$ is not supersolvable and $|Q| \geq 1440$. By Lemma 5.1 the first condition forces $S \cong P\Omega_8^+(p^f)$ with $p$ odd. Then $|\mathrm{Out}(S)| = 24f$, so the second condition forces $f \geq 60$.

# 6 Extensions by groups of prime-power order

Theorem 4.1 is not limited to almost simple groups. When $G/S$ is a $p$-group, its subgroup indices are the powers of $p$, and the averaging in Theorem 4.1 makes their number irrelevant.

To see why, compare the two theorems when $G/S$ has order $p^k$. Its subgroup indices are $1, p, ..., p^k$. In Theorem 3.1 the factor is $\kappa(G/S) = k + 1$, which is unbounded.

In Theorem 4.1 a coset with $h = p^j$ counts only $1/p^j$. The factor becomes at most $1 + 1/p + 1/p^2 + ... < p/(p - 1) \leq 2$, whatever $k$ is. Since $\mathcal{J}(S) - 1 \leq 1/2$ for all but three simple groups (Lemma 7.7), the product is below 1.

**Lemma 6.1.** *If $|P| = p^k$ with $p$ prime, then $\Lambda(P) = 1 + 1/p + ... + 1/p^k < p/(p - 1)$.*

*Proof.* A group of order $p^k$ has a subgroup of every order dividing $p^k$, so $\mathrm{Ind}(P) = \{1, p, ..., p^k\}$. For $x = p^b$ the sum in the definition of $\Lambda(P)$ is $\sum_{j=b}^k p^{b-j}$, which is largest at $b = 0$. ■

**Theorem 6.2.** *Let $S$ be a nonabelian simple normal subgroup of a finite group $G$. If $G/S$ has prime-power order, then $G$ satisfies the conjecture. In particular $S \times P$ satisfies the conjecture for every finite group $P$ of prime-power order.*

*Proof.* Let $|G/S| = p^k$ with $p$ prime. The quotient is nilpotent, so it satisfies the conjecture [3]. By Lemma 6.1, $\Lambda(G/S) < p/(p-1)$, so Theorem 4.1 applies whenever $\mathcal{J}(S) - 1 \leq (p-1)/p$. By Lemma 7.7 and the values $43/60$, $11/20$ and $11/21$ of Computation 1, this leaves only $S = A_5$ with $p \in \{2, 3\}$, and $S = L_2(7)$ or $A_6$ with $p = 2$.

For these four cases we use the sharper criterion (2) of Theorem 4.1. Let $x = p^b$. Every $h \in \mathrm{Ind}(G/S)$ with $h \geq x$ is a power $p^j$ with $j \geq b$, so $\gcd(x, h) = p^b$, and every $d \in P_x$ has $w_x(d) = p^b/d = 1/e$ with $e = d/p^b$. The number $e$ lies in the set $\mathcal{E} = \{p^i \ell : i \geq 0, \ell \in \mathrm{Ind}(S), \ell > 1\}$, and distinct $d$ give distinct $e$. So the sum in (2) is at most $\sum_{e \in \mathcal{E}} 1/e$. With $\mathrm{Ind}(A_5)$ and $\mathrm{Ind}(A_6)$ as in Lemma 4.2 and $\mathrm{Ind}(L_2(7)) = \{1, 7, 8, 14, 21, 24, 28, 42, 56, 84, 168\}$:

- $A_5$, $p = 2$: $\mathcal{E} = \{5 \cdot 2^i\} \cup \{15 \cdot 2^i\} \cup \{3 \cdot 2^i : i \geq 1\}$, with sum $2/5 + 2/15 + 1/3 = 13/15$.
- $A_5$, $p = 3$: $\mathcal{E} = \{5 \cdot 3^i\} \cup \{10 \cdot 3^i\} \cup \{20 \cdot 3^i\} \cup \{2 \cdot 3^i : i \geq 1\} \cup \{4 \cdot 3^i : i \geq 1\}$, with sum $(3/2)(1/5 + 1/10 + 1/20 + 1/6 + 1/12) = 9/10$.
- $L_2(7)$, $p = 2$: $\mathcal{E} = \{7 \cdot 2^i\} \cup \{21 \cdot 2^i\} \cup \{2^i : i \geq 3\} \cup \{3 \cdot 2^i : i \geq 3\}$, with sum $2/7 + 2/21 + 1/4 + 1/12 = 5/7$.
- $A_6$, $p = 2$: $\mathcal{E} = \{3 \cdot 2^i : i \geq 1\} \cup \{5 \cdot 2^i : i \geq 1\} \cup \{15 \cdot 2^i\} \cup \{9 \cdot 2^i : i \geq 2\} \cup \{45 \cdot 2^i\}$, with sum $1/3 + 1/5 + 2/15 + 1/18 + 2/45 = 23/30$.

All four sums are below 1, so Theorem 4.1 applies. ■

# 7 Bounds on $\mathcal{J}(S)$ for simple groups

This section proves the bounds on simple groups that Sections 5 and 6 used. Proposition 5.2 needs the test value $\kappa(G/S) \cdot (\mathcal{J}(S) - 1)$ to be below 1 for every almost simple group except the six of Lemma 4.2, and Theorem 6.2 needs $\mathcal{J}(S) - 1 \leq 1/2$ for all but three simple groups. The ideas of the paper are in Sections 3 and 4. This section checks that they apply to every almost simple group. A reader willing to take these bounds on trust can skip it.

The first factor of the test value is small, because $G/S$ is a subgroup of $\mathrm{Out}(S)$. The second depends on the simple group $S$, and no single argument bounds it for every simple group. So we go through the simple groups family by family, as the classification lists them, and bound $\mathcal{J}(S) - 1$ for each family. The plan is as follows.

- Section 7.1 quotes ten published results about the maximal subgroups of simple groups. Lemma 7.1 turns them into one formula that bounds $\mathcal{J}(S)$.
- Section 7.2 settles the 97 simple groups of order at most $10^7$ by computer. For these the test value of each of the 251 almost simple groups is known exactly.
- Sections 7.3 to 7.5 treat the simple groups of order above $10^7$, one family at a time. These are the alternating and sporadic groups (Section 7.3), the groups of Lie type of small rank (Section 7.4), and the classical groups of large dimension (Section 7.5).
- Section 7.6 collects these cases in Proposition 7.6 and Lemma 7.7.
- Section 7.7 proves the same results by hand for the groups $L_2(q)$, which make up 70 of the 97 small groups.

The diagram in the introduction shows the same plan.

Throughout this section $S$ is a nonabelian finite simple group, and we use the names of its families from Section 5.

For some families the meaning of $q$ needs a convention, and we follow [11]. The unitary group $U_n(q)$ is defined over $\mathbb{F}_{q^2}$, the group ${}^3D_4(q)$ over $\mathbb{F}_{q^3}$, and the group ${}^2E_6(q)$ over $\mathbb{F}_{q^2}$. For the Suzuki groups ${}^2B_2(q)$ and the Ree groups ${}^2F_4(q)$, $q$ is an odd power of 2. For the Ree groups ${}^2G_2(q)$, $q$ is an odd power of 3.

**What has to be shown.** Theorem 3.1 needs the test value $\kappa(G/S) \cdot (\mathcal{J}(S) - 1)$ to be below 1. Many groups $G$ share one socle $S$, so we bound the first factor by a number that depends on $S$ only. Put

$$\mu(S) = \max\{\kappa(K) : K \leq \operatorname{Out}(S)\}.$$

If $G$ is almost simple with socle $S$, then $G/S$ is isomorphic to a subgroup of $\operatorname{Out}(S)$, so $\kappa(G/S) \leq \mu(S)$.

To find $\mu(S)$ one needs the subgroups of $\operatorname{Out}(S)$. A cruder bound needs only its order. Let $\tau(m)$ and $\sigma(m)$ be the number and the sum of the divisors of $m$. The elements of $\operatorname{Ind}(K)$ divide $|K|$, hence $|\operatorname{Out}(S)|$, so $\mu(S) \leq \tau(|\operatorname{Out}(S)|)$. Put

$$T(S) = (\mathcal{J}(S) - 1) \cdot \max(2, \tau(|\operatorname{Out}(S)|)).$$

Then

$$\text{test value of } (G, S) \leq \mu(S)(\mathcal{J}(S) - 1) \leq T(S). \tag{4}$$

So the single inequality $T(S) < 1$ settles every almost simple group with socle $S$. The aim of this section is Proposition 7.6: if $|S| > 10^7$, then $\mu(S)(\mathcal{J}(S) - 1) < 1$.

**Why $\mathcal{J}(S) - 1$ is small.** Let $m_1 = m_1(S)$ be the smallest index of a proper subgroup of $S$. Every term $1/d$ of $\mathcal{J}(S) - 1$ is at most $1/m_1$, so the question is how many terms there are and how they are spread. Every proper subgroup lies in a *maximal* subgroup, one contained in no larger proper subgroup. In a large simple group the maximal subgroups are few in kind and much smaller than the group.

In every family of Lie type, the order of the group is about a fixed power of $q$, and the index of every proper subgroup is at least a smaller fixed power of $q$. So when $q$ or $n$ grows, the subgroups become relatively smaller and the bounds below improve.

## 7.1 Results from the literature

The bounds in this section rest on ten published results about the maximal subgroups of simple groups. We quote them here and use them in Sections 7.3 to 7.5.

Put $E = e^\gamma + 1 < 2.7811$, where $\gamma$ is Euler's constant. References in square brackets in this list are to Garonzi and Margolis [11].

All ten results serve one inequality, (R2). It bounds $\mathcal{J}(S) - 1$ by a sum over the maximal subgroups $M$ of $S$, with terms of size about $\mathcal{J}(M)/[S : M]$. The other results bound the three quantities in it. The size of $\mathcal{J}(M)$ is bounded by a multiple of $\ln\ln|M|$ in (R1) and (R3). The number of maximal subgroups is bounded in (R4), (R5), (R7) and (R9). The index $[S : M]$ is bounded from below by $m_1$ in (R6), (R7), (R9) and (R10).

Two results do something else: (R8) treats the alternating groups directly, and (R10) also gives $|\operatorname{Out}(S)|$.

**(R1)** (Robin [26]) $\sigma(m)/m \leq \mathcal{B}(m)$ for $m \geq 3$, where $\mathcal{B}(x) = e^{\gamma} \ln \ln x + 0.6483/ \ln \ln x$. The function $\mathcal{B}$ is increasing for $x \geq 7$, and $\mathcal{B}(x) \leq E \ln \ln x$ for $x \geq 16$, because then $\ln \ln x > 1$.

**(R2)** [Lemma 2.2(2)] Let $M_1, ..., M_k$ be pairwise non-isomorphic maximal subgroups of $S$, and let $\mathcal{O}$ be the set of orders of the maximal subgroups of $S$ that are isomorphic to none of them. Then $\mathcal{J}(S) - 1 \leq \sum_i \mathcal{J}(M_i)/[S : M_i] + \sum_{m \in \mathcal{O}} \mathcal{B}(m)m/ |S|$.

**(R3)** [Lemma 2.4] If $S \neq A_5$, every maximal subgroup of $S$ has order at least 8.

**(R4)** [Lemma 4.3, from Liebeck [20]] Let $S$ be classical of dimension $n$, let $\delta = 2$ for unitary groups and $\delta = 1$ otherwise, and $Y = q^{3\delta n}$. The number $k$ of isomorphism types of maximal subgroups of $S$ of order at least $Y$ satisfies $k \leq 3n/2 + 14\sqrt{n} + 12 + \log_2 \log_2 q$.

**(R5)** [Lemma 4.4, from Häsä] A classical group $S$ has at most $2n^{5.2} + n \log_2 \log_2 q$ conjugacy classes of maximal subgroups.

**(R6)** [Lemma 4.5, Table 2] For classical $S$: $|S| \leq q^{n^2}$, $m_1 \geq q^{n-2}$, and $|S| \geq q^{n(n-2)/2}/4$. For unitary $S$: $|S| \geq q^{n^2-n}/3$. Table 2 gives a lower bound for $m_1$ in each family.

**(R7)** [Tables 3 and 5] For classical $S$ with $n \leq 12$, the number of isomorphism types of maximal subgroups is at most $c + \pi(f) \leq c + \log_2 \log_2 q$, where $\pi(f)$ is the number of prime divisors of $f$. For exceptional $S$ it is at most $c + \log_2 \log_2 q$. In both cases $|S| \leq q^r$, and Table 5 gives $m_1$ for the exceptional groups as a polynomial in $q$. For $G_2(4)$ we use instead $m_1 = 416$, the index of $J_2$ [8], which is smaller than the value 1365 of the polynomial. The constants $c$ and $r$ are listed for each family in Table 5.

**(R8)** [Proposition 3.2] $\mathcal{J}(A_n) < 4/3$ for $n \geq 9$.

**(R9)** [Table 1, from the ATLAS [8]] The order, $m_1$ and the number of isomorphism types of maximal subgroups of each sporadic group and of the Tits group.

**(R10)** (Steinberg [27, 3.4–3.6], Kleidman and Liebeck [18, Table 5.1.A] for the classical groups, and for the Suzuki and Ree groups [30, §§4.2.4, 4.5.3, 4.9.4]) The order of $\operatorname{Out}(S)$ for the groups of Lie type, as the product of the orders of the groups of diagonal, field and graph automorphisms. We use it in the form $|\operatorname{Out}(S)| = b'f$ with an integer $b' \leq b$, where $b$ is listed for each family in Table 5, and $|\operatorname{Out}(S)| \leq 2nf$ for classical groups with $n \geq 13$. (Kleidman and Liebeck [18, Theorem 5.2.2 and Table 5.2.A], Mazurov [22, Theorem 3], Vasil'ev and Mazurov [29, Theorem], and Guest, Morris, Praeger and Spiga [13, Table 4]) The number $m_1$ for the classical groups. For $U_n(2)$ with $n \geq 8$ even and $6 \nmid n$, and for $P\Omega^+_{2m}(3)$ with $m \geq 4$, the values printed in [18, Table 5.2.A] are too large. We use the correct values $2^{n-1}(2^n - 1)/3$, from [22, Theorem 3], and $3^{m-1}(3^m - 1)/2$, from [29, Theorem]; see also [13, Table 4]. In dimension at most 12 these agree with the values of $m_1$ found in GAP from the maximal subgroups, for example 10880 for $U_8(2)$ and 1080 for $O^+_8(3)$ as in the ATLAS [8].

We also use $\tau(m_1 m_2) \leq \tau(m_1)\tau(m_2)$ and $\tau(m) \leq 2\sqrt{m}$.

**Lemma 7.1 (after [11, Lemmas 2.3 and 2.4, Corollary 2.5]).**

*(a) $\sigma(m)/m \leq E \ln \ln m$ for every integer $m \geq 8$, and $\mathcal{J}(K) \leq \sigma(|K|)/\,|K|$ for every finite group $K$.*

*(b) If $S \neq A_5$ and $S$ has at most $\nu$ isomorphism types of maximal subgroups, then*

$$\mathcal{J}(S) - 1 \leq E \cdot (\nu/m_1) \cdot \ln \ln(|S|\,/m_1).$$

*Proof.* (a) For $m \geq 16$ this is (R1). For $8 \leq m \leq 15$ the largest value of $\sigma(m)/m$ divided by $\ln \ln m$ is 2.57, at $m = 12$, and $2.57 < E$. The orders of the subgroups of $K$ are distinct divisors of $|K|$, so $\mathcal{J}(K) = \sum |H|\,/\,|K| \leq \sigma(|K|)/\,|K|$, the sum being over one subgroup $H$ of each order.

(b) Apply (R2) with $M_1, ..., M_k$ a set of representatives of all the isomorphism types of maximal subgroups, so that $\mathcal{O}$ is empty and $k \leq \nu$. Each $M_i$ has order at least 8 by (R3) and at most $|S|\,/m_1$, so $\mathcal{J}(M_i) \leq E \ln \ln(|S|\,/m_1)$ by (a), and $[S : M_i] \geq m_1$. ■

Part (b) is the working formula of this section. It bounds $\mathcal{J}(S) - 1$ by the number of kinds of maximal subgroup, divided by the smallest index, times a logarithm that grows very slowly. In a family of Lie type the first factor is almost constant and the second falls like a power of $1/q$, so the bound tends to 0 as $q$ grows.

**Example 8** ($L_3(17)$ and $L_3(13)$)**.** The group $L_3(17)$ has order 6950204928, smallest index $m_1 = 307$, at most $\nu = 9$ kinds of maximal subgroup, and $|\operatorname{Out}(S)| = 2$. Lemma 7.1(b) gives $\mathcal{J}(S) - 1 \leq 2.7811 \cdot (9/307) \cdot \ln \ln(|S|\,/307) < 0.231$, and so $T(S) < 2 \cdot 0.231 < 1$. For $L_3(13)$, of order 270178272, the same formula gives $\mathcal{J}(S) - 1 \leq 0.363$, but here $|\operatorname{Out}(S)| = 6$ has four divisors, and $4 \cdot 0.363 > 1$. The formula is too weak for this group. It is one of the 18 groups of Table 2, where a direct computation gives $\mathcal{J}(S) - 1 \leq 0.03$.

## 7.2 Computations for the groups of small order

This subsection settles by computer the 97 simple groups of order at most $10^7$, and the 251 almost simple groups built on them.

Four statements in this paper were obtained by computer. They are set apart as Computations 1 to 4, and each is a finite statement about explicitly listed groups. The other numbers in the tables and proofs of this section are values of explicit formulas that are stated in the text.

The computer does not search for coset partitions. For a group of moderate size, GAP can list the maximal subgroups, then theirs, and so on, and so find the order of every subgroup. That gives $\operatorname{Ind}(S)$ and $\mathcal{J}(S)$ exactly, and Theorem 3.1 does the rest.

*Software.* Computations 1, 2 and 4 were done in GAP 4.16.1 [10] with the libraries TomLib 1.2.11 [24] and CTblLib 1.3.11 [6] and the package ClassicalMaximals 1.1 [14].

*Checks.* Each of the four computations was done twice, with two programs written separately, and for Computations 1 and 2 by different methods. The two sets of results agree. For Computation 4 the second program gives bounds at or below those of Table 2. The programs, their output, and a comparison of the quoted data (R6), (R7) and (R10) with GAP are in the repository given under Data availability at the end of the paper.

> **Computation 1.** There are 97 nonabelian simple groups of order at most $10^7$. For each of them, and for $M_{23}$, $M_{24}$, $J_3$, HS and McL, the set $\operatorname{Ind}(S)$ has been computed exactly. Among these

> 102 groups, $\mathcal{J}(S) - 1 > 1/2$ only for $A_5$ (43/60), $A_6$ (11/20) and $L_2(7)$ (11/21), and $\mathcal{J}(S) - 1 < 0.06$ for the five sporadic groups named.

*Method.* The list of 97 groups is GAP's, and it agrees with a count made from the order formulas of the classification. In the first program $\mathrm{Ind}(S)$ is obtained recursively from the conjugacy classes of maximal subgroups computed by GAP, which takes them from TomLib where it can, and for the ten sporadic groups with a table of marks it is read from that table. The second program does not use tables of marks. It uses the fact that the set of subgroup orders of a group $K$ consists of $|K|$ and the subgroup orders of the maximal subgroups of $K$, and applies this recursively, starting from the maximal subgroups of $S$ given by GAP's routines for alternating groups, by ClassicalMaximals, or by the ATLAS of Group Representations through the package AtlasRep [31]. The lists of maximal subgroups were compared with the orders recorded in CTblLib. For $U_3(8)$ the maximal subgroups were constructed directly, because ClassicalMaximals 1.1 returns a subfield subgroup of the wrong order for $\mathrm{SU}(3,8)$; this is corrected in version 1.2. Their orders 10752, 1512, 216, 162 and 57 agree with CTblLib.

> **Computation 2.** There are 251 almost simple groups $G$ whose socle $S$ has order at most $10^7$, one for each such $S$ and each conjugacy class of subgroups of $\mathrm{Out}(S)$. For each of them the test value $\kappa(G/S) \cdot (\mathcal{J}(S) - 1)$ has been computed exactly. It is below 1 except for $S_5$ (43/30), $\mathrm{PGL}(2,7)$ (22/21), $S_6$, $\mathrm{PGL}(2,9)$ and $M_{10}$ (11/10 each), and $\mathrm{Aut}(A_6)$ (33/20). The largest value below 1 is 23/30, for $S_7$.

*Method.* The test value needs only $\mathrm{Ind}(S)$, from Computation 1, and the number of indices of $G/S$, a subgroup of $\mathrm{Out}(S)$. The programs of Computation 1 compute it for all 251 groups. The second program, written separately, builds $\mathrm{Aut}(S)$ with GAP's automorphism group routine, finds $\mathrm{Ind}(S)$ and $\mathrm{Ind}(G/S)$ from the classes of subgroups, and gives the same 251 values.

## 7.3 Alternating and sporadic groups

We now treat the simple groups of order above $10^7$ one family at a time, beginning with the alternating and sporadic groups.

**Lemma 7.2.** *If $S$ is an alternating group, a sporadic group or the Tits group, and $|S| > 10^7$, then $T(S) < 1$.*

*Proof.* The alternating groups of order above $10^7$ are the $A_n$ with $n \geq 11$. For them $|\mathrm{Out}(S)| = 2$ and $\mathcal{J}(S) - 1 < 1/3$ by (R8), so $T(S) < 2/3$.

The sporadic groups and the Tits group have $|\mathrm{Out}(S)| \leq 2$ [8], so $T(S) = 2(\mathcal{J}(S) - 1)$. Twenty-two of them have order above $10^7$. For $M_{23}$, $M_{24}$, $J_3$, $\mathrm{HS}$ and $\mathrm{McL}$, Computation 1 gives $T(S) < 0.12$. For the other seventeen, Lemma 7.1(b) with the data of (R9) gives the bounds on $\mathcal{J}(S) - 1$ in Table 1, all below $1/2$. ■

| He | Ru | Suz | O'N | $\mathrm{Co}_3$ | $\mathrm{Co}_2$ | $\mathrm{Fi}_{22}$ | HN | ${}^2F_4(2)'$ |
| --- | --- | --- | --- | --- | --- | --- | --- | --- |
| 0.037 | 0.030 | 0.075 | 0.001 | 0.432 | 0.043 | 0.033 | 0.002 | 0.024 |

Table 1: Upper bounds on $\mathcal{J}(S) - 1$ from Lemma 7.1(b) and (R9). For $\mathrm{Ly}$, $\mathrm{Th}$, $\mathrm{Fi}_{23}$, $\mathrm{Co}_1$, $J_4$, $\mathrm{Fi}_{24'}$, $\mathbb{B}$ and $\mathbb{M}$ the bound is below 0.005.

## 7.4 Groups of Lie type of small rank

This subsection treats the groups of Lie type of small rank, which are the classical groups of dimension $n \leq 12$ and the exceptional groups. Table 5 in the appendix lists, for each of the 45 families, the constants $c$ and $r$ of (R7), the constant $b$ of (R10), and a constant $a$ such that $m_1 \geq q^a$ whenever $q \geq 16$. The last inequality follows from the lower bounds for $m_1$ in (R6) and the formulas for $m_1$ in (R7).

The idea of the next lemma is to fix a family, for example $L_3(q)$, and let $q$ grow. Write $q = 2^u$. Lemma 7.1(b) and the order of $\operatorname{Out}(S)$ give a bound $F(u)$ for $T(S)$. It has four constants, read from the tables of the appendix.

- $c$ counts the kinds of maximal subgroup.
- $r$ bounds the order: $|S| \leq q^r$.
- $a$ bounds the smallest index: $m_1 \geq q^a$.
- $b$ bounds $|\operatorname{Out}(S)|$.

The factor $2^{-au} = q^{-a}$ falls exponentially in $u$, and everything else grows like a power of $u$. So $F$ is decreasing, and its value at $u = 12$ covers every $q \geq 4096$.

The graph shows $F$ for four families on a logarithmic scale. The groups to the left of the dotted line are checked one at a time in Computation 3.

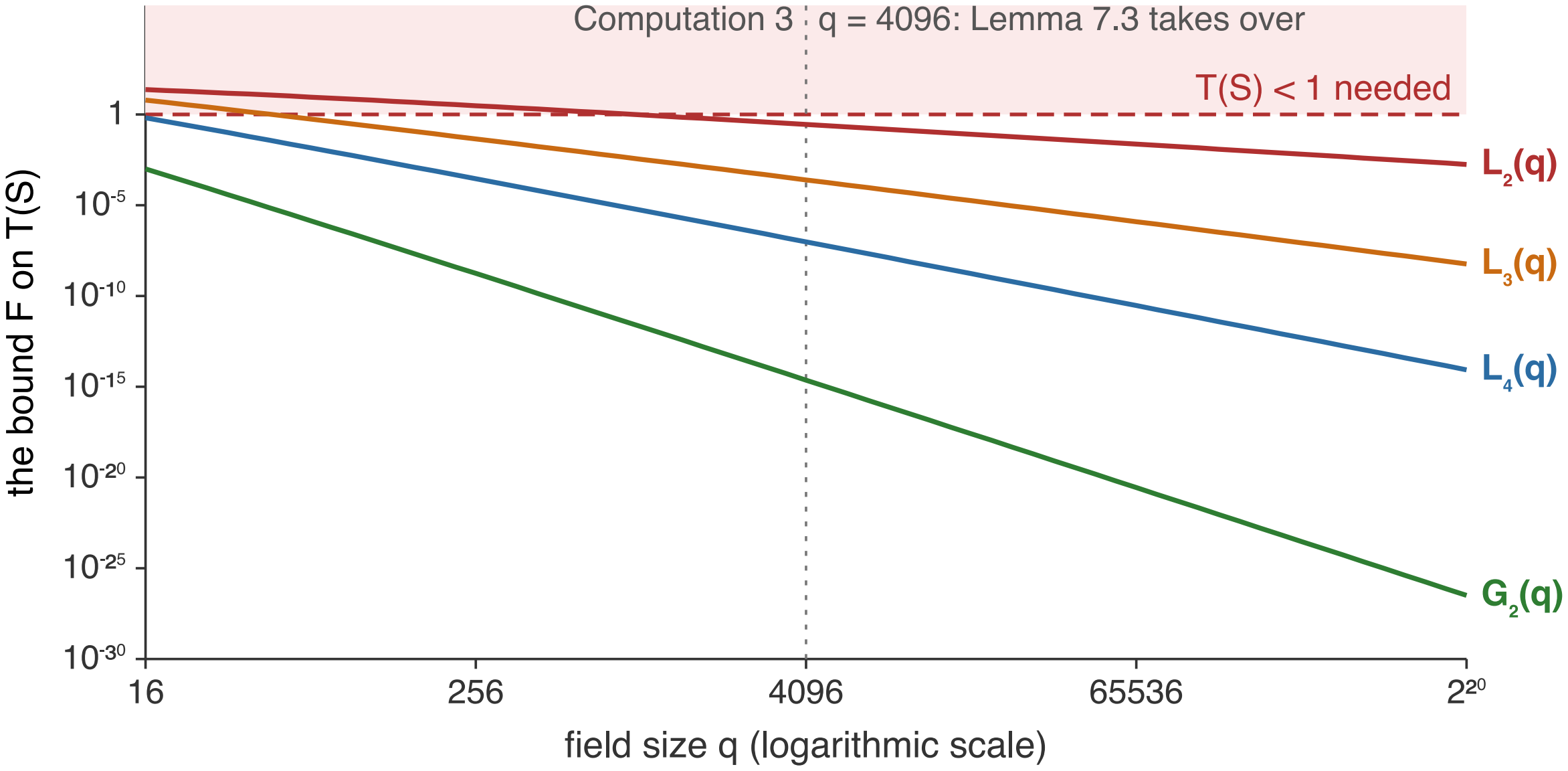

**Lemma 7.3.** *Let $q \geq 16$, let $c$, $r$, $a$, $b$ be the constants of the family of $S$, let $\tau^*(b)$ be the largest number of divisors of an integer in $[1, b]$, and put $u = \log_2 q$. Then*

$$T(S) \leq F(u) := E \cdot \tau^*(b) \cdot 2\sqrt{u} \cdot (c + \log_2 u) \cdot \ln(ru \ln 2) \cdot 2^{-au},$$

*and $F$ is decreasing for $u \geq 4$. In particular $T(S) < 2.6 \cdot 10^{-4}$ for $q \geq 4096$, and for $S = L_2(q)$, $T(S) < 1.9 \cdot 10^{-3}$ for $q \geq 2^{20}$.*

*Proof.* By (R7), $S$ has at most $\nu = c + \log_2 u$ isomorphism types of maximal subgroups, and $|S| / m_1 \leq q^r$, so $\ln \ln(|S| / m_1) \leq \ln(ru \ln 2)$. Also $m_1 \geq q^a = 2^{au}$. Lemma 7.1(b) gives $\mathcal{J}(S) - 1 \leq$ $E(c + \log_2 u)\ln(ru \ln 2)2^{-au}$. By (R10), $\tau(|\operatorname{Out}(S)|) \leq \tau^*(b)\tau(f) \leq \tau^*(b) \cdot 2\sqrt{f} \leq \tau^*(b) \cdot 2\sqrt{u}$, and the right side is at least 2.

For the monotonicity,

$$(\ln F)'(u) = \frac{1}{2u} + \frac{1}{u \ln 2 \cdot (c + \log_2 u)} + \frac{1}{u \ln(ru \ln 2)} - a \ln 2.$$

In every row of Table 5 we have $c \geq 4$, $r \geq 4$ and $a \geq 1$. So for $u \geq 4$ the three positive terms are at most $0.125 + 0.061 + 0.104 < 0.3$, and $a \ln 2 \geq 0.69$. The values of $F$ at $u = 12$, and at $u = 20$ for $L_2$, are in the last column of Table 5. ■

> **Computation 3.** For every $S$ of this subsection with $|S| > 10^7$ and $q \leq 4096$ ($q \leq 2^{20}$ for $L_2(q)$), the number
>
> $$E \cdot (\nu/m_1) \cdot \ln\ln(|S|/m_1) \cdot \max(2, \tau(|\operatorname{Out}(S)|))$$
>
> has been evaluated with the values of $|S|$, $m_1$ and $|\operatorname{Out}(S)|$ from (R7) and (R10), and with $\nu = c + \pi(f)$ for classical groups and $\nu = c + \lfloor \log_2 \log_2 q \rfloor$ for exceptional groups. It is below 1 for all of these groups except the 18 groups of Table 2. By Lemma 7.1(b) and (R7), $T(S) < 1$ for all but those 18.

*Method.* A program in exact integer arithmetic for $|S|$, $m_1$ and $|\operatorname{Out}(S)|$. The only floating-point quantity is the double logarithm, which is rounded up. The largest value below 1 is 0.973, for $U_4(4)$.

> **Computation 4.** For each of the 18 groups $S$ of Table 2, $\mathcal{J}(S) - 1$ is at most the bound in the table.

*Method.* For $L_3(8)$, $L_3(9)$, $L_3(11)$, $O_8^+(2)$ and $O_8^-(2)$ the table of marks is in TomLib and the bound is the exact value. For the other thirteen groups it is obtained from (R2) with $\mathcal{O}$ empty, where each $\mathcal{J}(M_i)$ is bounded either by $\sigma(|M_i|)/|M_i|$ (Lemma 7.1(a)) or by applying (R2) again to $M_i$; the proof of (R2) uses only that every proper subgroup lies in a maximal subgroup, so (R2) holds for every finite group in place of $S$. All bounds are computed as rational numbers and rounded up in the table. The maximal subgroups of $S$ are taken from CTblLib for $L_6(2)$, $L_7(2)$, $O_8^+(3)$ and $S_8(2)$, and from ClassicalMaximals for the other nine. For these nine groups the numbers of classes and the orders of the maximal subgroups agree with those given by the implementation of ClassicalMaximals in Magma 2.29 [5], of which the GAP package is a translation. This comparison would catch an error made in the translation, but not one common to both programs.

The same computation for the five groups that came closest to 1 in Computation 3 ($U_4(4)$, $U_6(2)$, $L_4(7)$, $L_4(8)$ and $L_9(2)$, with values between 0.88 and 0.98) gives bounds on $\mathcal{J}(S) - 1$ between 0.004 and 0.021. So no group of order above $10^7$ depends on a quoted constant being exactly right.

| $S$ | $\mathrm{Out}(S)$ | $\mu(S)$ | $\mathcal{J}(S) - 1 \leq$ | $S$ | $\mathrm{Out}(S)$ | $\mu(S)$ | $\mathcal{J}(S) - 1 \leq$ |
| --- | --- | --- | --- | --- | --- | --- | --- |
| $L_3(8)$ | $C_6$ | 4 | 0.0198 | $L_6(2)$ | $C_2$ | 2 | 0.1449 |
| $L_3(9)$ | $C_2^2$ | 3 | 0.0269 | $L_6(3)$ | $C_2^2$ | 3 | 0.0242 |
| $L_3(11)$ | $C_2$ | 2 | 0.0161 | $L_6(4)$ | $D_{12}$ | 6 | 0.0076 |
| $L_3(13)$ | $S_3$ | 4 | 0.0300 | $L_7(2)$ | $C_2$ | 2 | 0.0359 |
| $L_3(16)$ | order 24 | $\leq 8$ | 0.0118 | $L_8(2)$ | $C_2$ | 2 | 0.0350 |
| $L_4(4)$ | $C_2^2$ | 3 | 0.0577 | $O_8^+(2)$ | $S_3$ | 4 | 0.0236 |
| $L_4(5)$ | $D_8$ | 4 | 0.0216 | $O_8^+(3)$ | $S_4$ | 8 | 0.0325 |
| $L_5(3)$ | $C_2$ | 2 | 0.0694 | $O_8^-(2)$ | $C_2$ | 2 | 0.0234 |
| $L_5(4)$ | $C_2^2$ | 3 | 0.0279 | $S_8(2)$ | trivial | 1 | 0.0872 |

Table 2: The 18 groups of Computation 3, with the bounds of Computation 4. In every row $\mu(S)$ times the bound is at most 0.3.

## 7.5 Classical groups of dimension at least 13

The last family is the classical groups of dimension $n \geq 13$. For large dimension $n$ the number of kinds of maximal subgroup is no longer bounded by a constant. The next lemma therefore splits the maximal subgroups into two sorts.

The *large* ones have order at least $Y = q^{3\delta n}$. They are few, about $3n/2$ kinds by (R4), and each has index at least $q^{n-2}$. They give the term $G_1$ below.

The *small* ones may be many, about $2n^{5.2}$ classes by (R5), but each is tiny compared with $S$. They give the term $G_2$. Both terms fall quickly when $n$ or $q$ grows.

The graph shows the resulting bound $\Psi(n, u)$ for $q = 2$, 3 and 4. It is below 1 except for $q = 2$ and $n \leq 16$. Those 14 groups are the subject of Lemma 7.5.

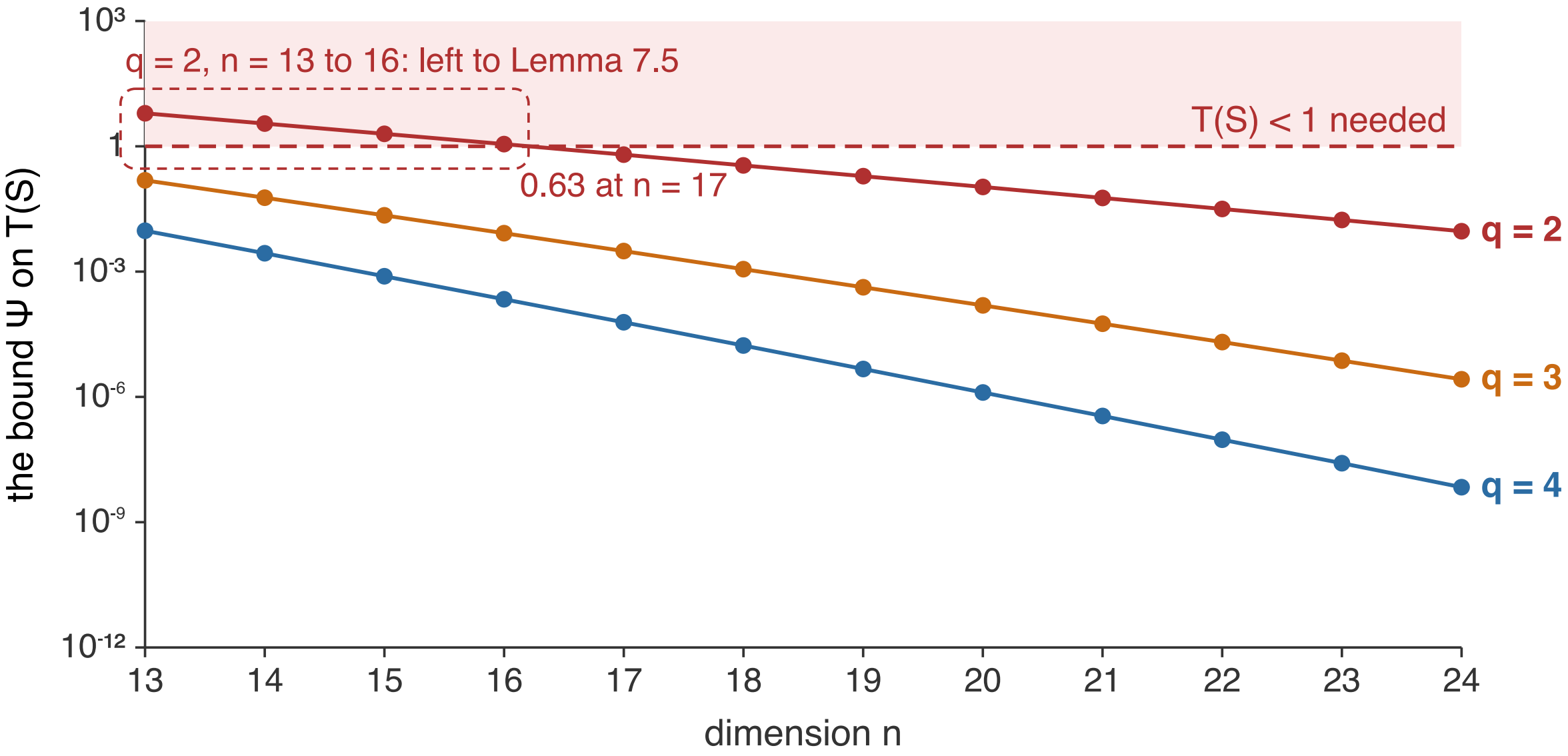

**Lemma 7.4.** *Let $S$ be a classical group of dimension $n \geq 13$, and $u = \log_2 q$. Then*

$$T(S) \leq \Psi(n, u) := 52G_1 + 63G_2,$$

$$G_1 = (nu)^{3/2}(2 \ln n + \ln u) \cdot 2^{-u(n-2)}, \quad G_2 = n^{5.7}u^{3/2}(\ln 3n + \ln u) \cdot 2^{-un(n-8)/2},$$

*and $\Psi$ is decreasing in $n$ and in $u$ for $n \geq 13$, $u \geq 1$. Since $\Psi(13, \log_2 3) < 0.154$ and $\Psi(17, 1) < 0.631$, we have $T(S) < 1$ unless $q = 2$ and $n \leq 16$.*

*Proof.* Apply (R2) with $M_1, ..., M_k$ the maximal subgroups of order at least $Y = q^{3\delta n}$, one for each isomorphism type.

*First sum.* $[S : M_i] \geq m_1 \geq q^{n-2}$ by (R6), and by Lemma 7.1(a) $\mathcal{J}(M_i) \leq E \ln \ln |S| \leq E \ln(n^2 \ln q) \leq E(2 \ln n + \ln u)$. By (R4), $k \leq 3n/2 + 14\sqrt{n} + 12 + \log_2 u$. For $n \geq 13$ we have $14\sqrt{n} \leq \left(14/\sqrt{13}\right)n$ and $12 \leq (12/13)n$, so the first three terms are at most $6.31n$, and $\log_2 u \leq u \leq nu/13$. So $k \leq 6.5nu$, and the first sum is at most $6.5E \cdot nu(2 \ln n + \ln u)2^{-u(n-2)}$.

*Second sum.* Every $m \in \mathcal{O}$ satisfies $8 \leq m < Y$ by (R3), so $\mathcal{B}(m)m \leq \mathcal{B}(Y)Y$ and $\mathcal{B}(Y) \leq E \ln(3\delta n \ln q) \leq E(\ln 3\delta n + \ln u)$ by (R1). By (R5), $|\mathcal{O}| \leq 2n^{5.2} + nu \leq 2.001n^{5.2}u$, because $nu \leq 13^{-4.2}n^{5.2}u$. If $S$ is not unitary, $Y/\,|S| \leq 4q^{3n-n(n-2)/2} = 4 \cdot 2^{-un(n-8)/2}$ by (R6), and the second sum is at most $8.004E \cdot n^{5.2}u(\ln 3n + \ln u)2^{-un(n-8)/2}$. If $S$ is unitary, $Y/\,|S| \leq 3 \cdot 2^{-un(n-7)}$ and the logarithm is $\ln 6n + \ln u$. Since $n(n-7) - n(n-8)/2 = n(n-6)/2 \geq 45$, the bound for unitary groups is smaller than the bound for the others.

*The factor from* $\mathrm{Out}(S)$. By (R10), $|\,\mathrm{Out}(S)| \leq 2nf \leq 2nu$, so $\max(2, \tau(|\,\mathrm{Out}(S)|)) \leq 2\sqrt{2nu}$.

Multiplying, $T(S) \leq 2\sqrt{2} \cdot 6.5E \cdot G_1 + 2\sqrt{2} \cdot 8.004E \cdot G_2$, and the two constants are below 51.2 and 63.

*Monotonicity.* For $n \geq 13$ and $u \geq 1$,

$$\begin{aligned}
\partial_u \ln G_1 &= \frac{3}{2u} + \frac{1}{u(2 \ln n + \ln u)} - (n-2) \ln 2 \leq 1.5 + 0.2 - 7.6, \\
\partial_n \ln G_1 &= \frac{3}{2n} + \frac{2}{n(2 \ln n + \ln u)} - u \ln 2 \leq 0.12 + 0.03 - 0.69, \\
\partial_u \ln G_2 &= \frac{3}{2u} + \frac{1}{u(\ln 3n + \ln u)} - (n(n-8)/2) \ln 2 \leq 1.5 + 0.28 - 22.5, \\
\partial_n \ln G_2 &= \frac{5.7}{n} + \frac{1}{n(\ln 3n + \ln u)} - u(n-4) \ln 2 \leq 0.44 + 0.03 - 6.2,
\end{aligned}$$

all negative. ■

**Lemma 7.5.** *$T(S) < 0.17$ for each of the 14 classical groups with $q = 2$ and $13 \leq n \leq 16$.*

*Proof.* These are $L_n(2)$ and $U_n(2)$ for $13 \leq n \leq 16$, and $S_n(2)$, $O_n^+(2)$ and $O_n^-(2)$ for $n = 14, 16$. Apply (R2) as in Lemma 7.4. Each $M_i$ has order at most $|S|\,/m_1$, so $\mathcal{J}(M_i) \leq \mathcal{B}(|S|\,/m_1)$, and $k \leq \lfloor 3n/2 + 14\sqrt{n} + 12 \rfloor$ by (R4). The orders in $\mathcal{O}$ are distinct divisors of $|S|$ below $Y$, so the second sum is at most $\mathcal{B}(Y)\Sigma/\,|S|$, where $\Sigma$ is the sum of the divisors of $|S|$ below $Y$. For $0 \leq s \leq 1$, each divisor $m < Y$ satisfies $m \leq m^s Y^{1-s}$, so $\Sigma \leq Y^{1-s}\sigma_s(|S|)$, where $\sigma_s$ is the sum of the $s$-th powers of the divisors. So

$$\mathcal{J}(S) - 1 \leq k \cdot \mathcal{B}\frac{|S| \, / m_1}{m_1} + \mathcal{B}(Y) \cdot Y^{1-s} \sigma_s \frac{|S|}{|S|}.$$

Table 3 gives the two terms, with the factorization of $|S|$, the best $s$ in $\{0, 1/40, ..., 1\}$, and $m_1$ from (R10). ■

| $S$ | $k$ | $m_1$ | first term $\leq$ | second term $\leq$ | $\max(2, \tau(\lvert \operatorname{Out}(S) \rvert))$ | $T(S) \leq$ |
|:---|---:|---:|---:|---:|:---:|---:|
| $L_{13}(2)$ | 81 | 8191 | 0.0837 | $1.7 \cdot 10^{-31}$ | 2 | 0.168 |
| $U_{13}(2)$ | 81 | 11183445 | 0.0001 | $4.8 \cdot 10^{-20}$ | 2 | 0.001 |
| $L_{14}(2)$ | 85 | 16383 | 0.0454 | $4.0 \cdot 10^{-38}$ | 2 | 0.091 |
| $U_{14}(2)$ | 85 | 44736512 | $< 0.0001$ | $8.6 \cdot 10^{-26}$ | 2 | 0.001 |
| $S_{14}(2)$ | 85 | 8128 | 0.0790 | $3.8 \cdot 10^{-13}$ | 2 | 0.158 |
| $O_{14}^{+}(2)$ | 85 | 8128 | 0.0759 | $2.4 \cdot 10^{-9}$ | 2 | 0.152 |
| $O_{14}^{-}(2)$ | 85 | 8127 | 0.0760 | $2.7 \cdot 10^{-9}$ | 2 | 0.152 |
| $L_{15}(2)$ | 88 | 32767 | 0.0242 | $2.3 \cdot 10^{-45}$ | 2 | 0.049 |
| $U_{15}(2)$ | 88 | 178951509 | $< 0.0001$ | $1.1 \cdot 10^{-31}$ | 4 | 0.001 |
| $L_{16}(2)$ | 92 | 65535 | 0.0130 | $4.0 \cdot 10^{-53}$ | 2 | 0.026 |
| $U_{16}(2)$ | 92 | 715816960 | $< 0.0001$ | $4.8 \cdot 10^{-39}$ | 2 | 0.001 |
| $S_{16}(2)$ | 92 | 32640 | 0.0227 | $6.3 \cdot 10^{-20}$ | 2 | 0.046 |
| $O_{16}^{+}(2)$ | 92 | 32640 | 0.0220 | $1.8 \cdot 10^{-15}$ | 2 | 0.044 |
| $O_{16}^{-}(2)$ | 92 | 32639 | 0.0220 | $1.8 \cdot 10^{-15}$ | 2 | 0.044 |

Table 3: The bound of Lemma 7.5 for the classical groups with $q = 2$ and $13 \leq n \leq 16$.

## 7.6 The bound for the groups of order above $10^7$

Sections 7.3 to 7.5 cover every simple group of order above $10^7$. Together they give the following.

**Proposition 7.6.** *If $|S| > 10^7$, then $\mu(S)(\mathcal{J}(S) - 1) < 1$.*

*Proof.* By (4) it suffices to show that $T(S) < 1$ or that $\mu(S)(\mathcal{J}(S) - 1) < 1$. If $S$ is alternating, sporadic or the Tits group, $T(S) < 1$ by Lemma 7.2. Let $S$ be of Lie type. If $S$ is classical of dimension $n \geq 13$, then $T(S) < 1$ by Lemmas 7.4 and 7.5. Otherwise, if $q > 4096$ (for $L_2(q)$: $q > 2^{20}$), then $T(S) < 1$ by Lemma 7.3. In the remaining cases either $T(S) < 1$ by Computation 3, or $S$ is one of the 18 groups of Table 2, and $\mu(S)(\mathcal{J}(S) - 1) < 1$ by Computation 4. ■

Section 6 uses a weaker bound, which holds for all but three simple groups and does not involve $\operatorname{Out}(S)$.

**Lemma 7.7.** *Let $S$ be a nonabelian finite simple group other than $A_5$, $A_6$ and $L_2(7)$. Then $\mathcal{J}(S) - 1 \leq 1/2$.*

*Proof.* If $|S| \leq 10^7$, this is Computation 1. Let $|S| > 10^7$. In the proof of Proposition 7.6, either $T(S) < 1$, which gives $\mathcal{J}(S) - 1 < 1/2$ because $T(S) \geq 2(\mathcal{J}(S) - 1)$, or $S$ is one of the 18 groups of Table 2, where every bound in the table is below $1/2$. ■

## 7.7 The groups $L_2(q)$ without a computer

Of the 97 simple groups of order at most $10^7$, 70 are groups $L_2(q)$, with $4 \leq q \leq 271$. For this family the computations are not needed. In this subsection we prove Theorem 1.1 by hand for every almost simple group with socle $L_2(q)$, so for these groups Computations 1 to 3 serve only as a check. The quotient $G/S$ is abelian here, so the proof also does not use Menon's preprint.

This is possible because the list of maximal subgroups of $L_2(q)$ is short, explicit and the same for every $q$. It is due to Dickson. Every proper subgroup lies in a subgroup of the list, so its order divides one of four or five known numbers. Then $\mathcal{J}(S) - 1$ is at most the sum of all those divisors, divided by $|S|$.

Let $q = p^f \geq 4$ with $p$ prime, let $d = \gcd(2, q-1)$, and let $S = L_2(q)$, of order $q(q^2-1)/d$. By Dickson's theorem [17, II.8.27], in the form stated by Giudici [12, Theorems 2.1 and 2.2], every maximal subgroup of $S$ is one of the following.

- The stabilizer of a point of the projective line, of order $q(q-1)/d$.
- A dihedral group of order $2(q-1)/d$ or $2(q+1)/d$.
- For $q$ odd only, $A_4$, $S_4$ or $A_5$.
- A subfield subgroup $\mathrm{PGL}(2, q_0)$ or $L_2(q_0)$, where $q = q_0^r$ for a prime $r$. It has order at most $q_0^3$.

Every proper subgroup of $S$ lies in a maximal subgroup $M$, so its order divides $|M|$. Distinct indices of subgroups of $S$ correspond to distinct orders, so

$$\mathcal{J}(S) - 1 \leq \frac{1}{|S|} \sum_{o \in D,\, o < |S|} o, \tag{5}$$

where $D$ is any set of positive integers that contains the order of every proper subgroup of $S$, for instance the set of divisors of the orders of the maximal subgroups. Only the orders matter here, not the number of conjugacy classes of each order, because subgroups of the same order have the same index. Bounding the sum over the divisors of each $|M|$ by $\sigma(|M|)$ and using $\sigma(m)/m = \sum_{k \mid m} 1/k \leq 1 + \ln m$ gives the following bound.

**Lemma 7.8.** *Let $q = p^f \geq 4$. Then $\mathcal{J}(L_2(q)) - 1 \leq A(q)$, where*

$$A(q) = \frac{2(1+\ln q)}{q+1} + \frac{6(1+\ln(q+1))}{q^2-1} + \frac{512}{q(q^2-1)} + \varepsilon \frac{2\left(1+\frac{3}{2}\ln q\right)\left(\sqrt{q}+\log_2 \log_2 q\right)}{q^2-1},$$

*with $\varepsilon = 0$ if $f = 1$ and $\varepsilon = 1$ if $f \geq 2$.*

*Proof.* We bound $\sigma(|M|)/|S|$ for each kind of maximal subgroup and add.

- The point stabilizer has order $q \cdot (q-1)/d$, a product of coprime factors. Since $\sigma(q)/q < p/(p-1) \leq 2$, its term is at most $2(1+\ln q)\,|M|/|S| = 2(1+\ln q)/(q+1)$.
- If $n = 2^a m$ with $m$ odd, then $\sigma(2n)/\sigma(n) = (2^{a+2}-1)/(2^{a+1}-1) \leq 3$. A dihedral group of order $2n$ with $n = (q \pm 1)/d \leq q+1$ therefore has $\sigma(2n) \leq 3n(1+\ln(q+1))$. The two values of $n$ add up to $2q/d$, which gives the second term.
- $\sigma(12) + \sigma(24) + \sigma(60) = 28 + 60 + 168 = 256$ and $d \leq 2$, which gives the third term.
- Subfield subgroups occur only when $f \geq 2$. For $r = 2$ the order is at most $q^{3/2}$, and $\sigma(|M|) \leq q^{3/2}\left(1+\frac{3}{2}\ln q\right)$. For each prime $r \geq 3$ the order is below $q$, because $|\mathrm{PGL}(2, q_0)| = q_0(q_0^2-1) < q_0^3 \leq q$, so $\sigma(|M|) < q(1+\ln q)$, and $f$ has at most $\log_2 f \leq \log_2 \log_2 q$ prime divisors. With $d \leq 2$ this gives the fourth term.

■

**Example 9** ($L_2(8)$)**.** Here $|S| = 504$ and $d = 1$. The maximal subgroups have orders $8 \cdot 7 = 56$, $2 \cdot 7 = 14$ and $2 \cdot 9 = 18$; there are no subgroups $A_4$, $S_4$, $A_5$ because $q$ is even, and the subfield subgroup $L_2(2)$, of order 6, lies in the dihedral group of order 18. The divisors of 56, 14 and 18 are 1, 2, 3, 4, 6, 7, 8, 9, 14, 18, 28, 56, with sum 156, so $\mathcal{J}(S) - 1 \leq \frac{156}{504} = \frac{13}{42}$. This is the row $q = 8$ of Table 4. The exact value is $16/63$, a little smaller, because $L_2(8)$ has no subgroup of order 28.

Lemma 7.8 turns Dickson's list into one function $A(q)$, which behaves like $2 \ln q/q$. The outer automorphisms contribute a factor at most $2\sqrt{2 \log_2 q}$. The product of the two bounds the test value.

The graph shows this bound for $q \leq 1000$. The squares are the rows of Table 4, the dots are the values $\tau(df) \cdot A(q)$ for each prime power $q$, and the curve is the bound used for all $q \geq 128$. Only the four red squares are not below 1. They are the three groups $A_5$, $L_2(7)$ and $A_6$.

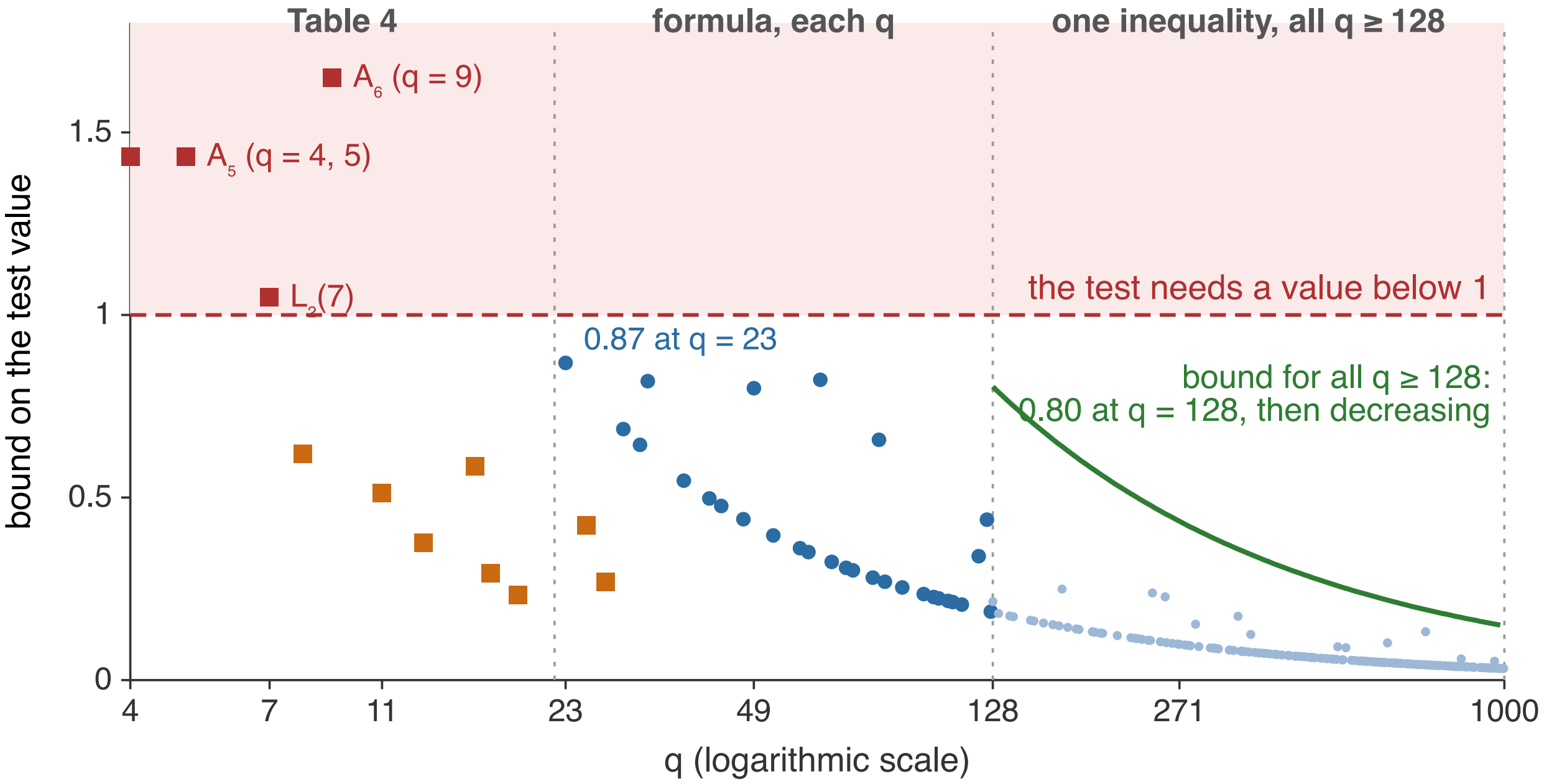

**Proposition 7.9.** *Let $G$ be almost simple with socle $S = L_2(q)$. Then the test value of $(G, S)$ is below 1, unless $G$ is $S_5$ or $\mathrm{PGL}(2, 7)$, or $S \cong A_6$ and $G \neq S$. In each of these cases $G$ satisfies the conjecture by Theorem 4.1, and in every other case by Theorem 3.1. The proof uses no computation by machine beyond the evaluation of explicit formulas.*

*Proof.* The quotient $G/S$ is a subgroup of $\mathrm{Out}(S) \cong C_d \times C_f$ [12, Section 2]. It is abelian, so it satisfies the conjecture [3], it has a subgroup of every order dividing $|G/S|$, and $\kappa(G/S) = \tau(|G/S|) \leq \tau(df) \leq 2\sqrt{df} \leq 2\sqrt{2 \log_2 q}$.

*Large $q$.* We take $\varepsilon = 1$ for every $q$, which only increases $A(q)$. At $q = 128$ the product $2\sqrt{2 \log_2 q} \cdot A(q)$ is below 0.81. Each of the four terms of $A(q)$, multiplied by $\sqrt{\ln q}$, decreases for $q \geq 8$. For the first term the derivative of the logarithm is $1/(2q \ln q) + 1/(q(1 + \ln q)) - 1/(q + 1)$, which is negative for $q \geq 8$. Each of the other three terms has a factor $1/(q^2 - 1)$, whose logarithm has derivative below $-2/q$, and the logarithms of the remaining factors, with that of $\sqrt{\ln q}$, have derivatives that add up to at most $1.4/q$ for $q \geq 8$. (The largest case is the fourth term: $0.24/q$ for

$\sqrt{\ln q}$, $0.37/q$ for $1 + \frac{3}{2} \ln q$ and $0.75/q$ for $\sqrt{q} + \log_2 \log_2 q$.) So the test value is below 1 for every $q \geq 128$.

*Middle $q$.* For the 29 prime powers $q$ with $23 \leq q < 128$ other than 25 and 27, the number $\tau(df) \cdot A(q)$ is at most 0.87, the largest value being at $q = 23$.

*Small $q$.* For the ten prime powers $q < 23$, and for $q = 25$ and 27, we use (5) with $D$ the set of divisors of the orders of the maximal subgroups listed in Table 4, except that for $q = 9$, 11 and 19 the subgroup $A_5$ contributes only the orders 1, 2, 3, 4, 5, 6, 10, 12 and 60 of its own subgroups (Lemma 4.2). The test value is below 1 except for $q = 4$, 5, 7 and 9.

*The exceptions.* Here $S \cong A_5$, $L_2(7)$ or $A_6$, and $G$ is one of the six groups of Lemma 4.2, which settles them by Theorem 4.1. ■

| $q$ | $\lvert S\rvert$ | orders of maximal subgroups | bound on $\mathcal{J}(S) - 1$ | $\tau(df)$ | product |
|---:|---:|:---|---:|:---:|---:|
| 4, 5 | 60 | 12, 10, 6 | 43/60 (exact) | 2 | 1.434 |
| 7 | 168 | 24, 21 | 11/21 (exact) | 2 | 1.048 |
| 8 | 504 | 56, 18, 14 | 13/42 | 2 | 0.620 |
| 9 | 360 | 60, 36, 24 | 11/20 (exact) | 3 | 1.650 |
| 11 | 660 | 60, 55, 12 | 169/660 (exact) | 2 | 0.513 |
| 13 | 1092 | 78, 14, 12 | 205/1092 (exact) | 2 | 0.376 |
| 16 | 4080 | 240, 60, 34, 30 | 53/272 | 3 | 0.585 |
| 17 | 2448 | 136, 24, 18, 16 | 179/1224 (exact) | 2 | 0.293 |
| 19 | 3420 | 171, 60, 20, 18 | 397/3420 (exact) | 2 | 0.233 |
| 25 | 7800 | 300, 120, 26, 24 | 1099/7800 | 3 | 0.423 |
| 27 | 9828 | 351, 28, 26, 12 | 659/9828 | 4 | 0.269 |

Table 4: The groups $L_2(q)$ for which Lemma 7.8 is too weak. The third column lists the distinct orders of the maximal subgroups from Dickson's theorem [12]. The fourth is the bound (5), exact where marked, in agreement with Computation 1. The last column is $\tau(df)$ times the bound, rounded up, an upper bound on the test value.

**Data availability.** The code, logs and data for the computations, and formal proofs in Lean 4 of Theorem 3.1 and, with Lemma 7.1 and (R1)–(R10) as hypotheses, of the bounds $T(S) < 1$ that Lemmas 7.3 and 7.4 give beyond the range of Computation 3, are available at `github.com/glwhart/herzog-schoenheim-almost-simple` and will be deposited at Zenodo. The file `COMPUTATIONS.md` there maps each computation in this paper to its programs, its output, and the independent second program that confirms it.

## Acknowledgements

This paper was written with substantial help from Claude (the models Claude Opus 5.5 and Claude Fable 5.2), an AI system made by Anthropic, used through Claude Code with access to GAP and to the BYU computing cluster. The plan of the paper is ours. Before any drafting, we worked through the proofs until we understood how they fit together, and we wrote many rounds of notes on what the paper should say and in what order. We chose the outline, the examples and the way each argument is presented. Claude drafted text from these notes, and we revised every section, most of them several times, to make the presentation clear. We are fully responsible for the content.

During a two-day run in November 2026, Claude surveyed the literature and proposed the counting argument behind Theorem 3.1. It then extended the argument to all almost simple groups, using the bounds of Garonzi and Margolis [11], and found the averaging of Theorem 4.1 while studying normal subgroups that are cyclic. It wrote and ran every computation in Section 7, wrote the Lean files, and wrote the code that draws the figures. The plots are drawn by programs from the computed values, and the diagrams are typeset from code. No figure was made by an image generator.

We checked this work in three ways. Separate Claude sessions read each argument as a referee would, without the reasoning that produced it. Second programs, written in separate sessions without access to the first ones, recomputed every number, and all of them agree. Both sets of programs take their subgroup data from GAP and compute the test value of Theorem 3.1 by the same formula, so in those two respects they are not independent. A further session checked that formula against Theorem 3.1. The values used with Theorem 4.1 (Lemma 4.2 and Theorem 6.2) are derived in the text, and a separate script recomputes them in exact arithmetic. For the groups $L_2(q)$ the proof without a computer in Section 7.7 agrees with the computed values.

# A The constants of Lemma 7.3

| family | $c$ | $r$ | $a$ | $b$ | $\tau^*$ | $F$ | family | $c$ | $r$ | $a$ | $b$ | $\tau^*$ | $F$ | family | $c$ | $r$ | $a$ | $b$ | $\tau^*$ | $F$ |
|---|---|---|---|---|---|---|---|---|---|---|---|---|---|---|---|---|---|---|---|---|
| $L_2$ | 5 | 4 | 1 | 2 | 2 | $1.8 \cdot 10^{-3}$ | $U_7$ | 11 | 49 | 10 | 14 | 6 | $7.7 \cdot 10^{-33}$ | $O_{10}^+$ | 20 | 100 | 8 | 8 | 4 | $1.6 \cdot 10^{-25}$ |
| $L_3$ | 9 | 9 | 2 | 6 | 4 | $2.5 \cdot 10^{-4}$ | $U_8$ | 17 | 64 | 12 | 16 | 6 | $6.7 \cdot 10^{-40}$ | $O_{12}^+$ | 31 | 144 | 10 | 8 | 4 | $1.5 \cdot 10^{-32}$ |
| $L_4$ | 14 | 16 | 3 | 8 | 4 | $9.7 \cdot 10^{-8}$ | $U_9$ | 16 | 81 | 14 | 18 | 6 | $4.0 \cdot 10^{-47}$ | $O_8^-$ | 10 | 64 | 6 | 8 | 4 | $1.4 \cdot 10^{-18}$ |
| $L_5$ | 12 | 25 | 4 | 10 | 4 | $2.3 \cdot 10^{-11}$ | $U_{10}$ | 25 | 100 | 16 | 20 | 6 | $3.6 \cdot 10^{-54}$ | $O_{10}^-$ | 19 | 100 | 8 | 8 | 4 | $1.5 \cdot 10^{-25}$ |
| $L_6$ | 23 | 36 | 5 | 12 | 6 | $1.6 \cdot 10^{-14}$ | $U_{11}$ | 16 | 121 | 18 | 22 | 6 | $1.5 \cdot 10^{-61}$ | $O_{12}^-$ | 21 | 144 | 10 | 8 | 4 | $1.1 \cdot 10^{-32}$ |
| $L_7$ | 14 | 49 | 6 | 14 | 6 | $2.6 \cdot 10^{-18}$ | $U_{12}$ | 26 | 144 | 20 | 24 | 8 | $1.9 \cdot 10^{-68}$ | ${}^2B_2$ | 4 | 6 | 2 | 1 | 1 | $3.5 \cdot 10^{-5}$ |
| $L_8$ | 20 | 64 | 7 | 16 | 6 | $8.9 \cdot 10^{-22}$ | $S_4$ | 9 | 16 | 3 | 2 | 2 | $3.5 \cdot 10^{-8}$ | $G_2$ | 11 | 14 | 5 | 2 | 2 | $2.4 \cdot 10^{-15}$ |
| $L_9$ | 21 | 81 | 8 | 18 | 6 | $2.4 \cdot 10^{-25}$ | $S_6$ | 17 | 36 | 5 | 2 | 2 | $4.0 \cdot 10^{-15}$ | ${}^2G_2$ | 5 | 8 | 3 | 1 | 1 | $1.1 \cdot 10^{-8}$ |
| $L_{10}$ | 29 | 100 | 9 | 20 | 6 | $7.9 \cdot 10^{-29}$ | $S_8$ | 18 | 64 | 7 | 2 | 2 | $2.7 \cdot 10^{-22}$ | ${}^3D_4$ | 12 | 29 | 9 | 3 | 2 | $1.1 \cdot 10^{-29}$ |
| $L_{11}$ | 21 | 121 | 10 | 22 | 6 | $1.5 \cdot 10^{-32}$ | $S_{10}$ | 16 | 100 | 9 | 2 | 2 | $1.6 \cdot 10^{-29}$ | $F_4$ | 19 | 52 | 15 | 2 | 2 | $3.5 \cdot 10^{-51}$ |
| $L_{12}$ | 31 | 144 | 11 | 24 | 8 | $7.0 \cdot 10^{-36}$ | $S_{12}$ | 24 | 144 | 11 | 2 | 2 | $1.4 \cdot 10^{-36}$ | ${}^2F_4$ | 9 | 28 | 10 | 1 | 1 | $1.0 \cdot 10^{-33}$ |
| $U_3$ | 8 | 9 | 2 | 6 | 4 | $2.3 \cdot 10^{-4}$ | $O_7$ | 12 | 49 | 5 | 2 | 2 | $3.2 \cdot 10^{-15}$ | $E_6$ | 27 | 78 | 16 | 6 | 4 | $2.5 \cdot 10^{-54}$ |
| $U_4$ | 13 | 16 | 4 | 8 | 4 | $2.3 \cdot 10^{-11}$ | $O_9$ | 21 | 81 | 7 | 2 | 2 | $3.2 \cdot 10^{-22}$ | ${}^2E_6$ | 25 | 82 | 20 | 6 | 4 | $8.2 \cdot 10^{-69}$ |
| $U_5$ | 10 | 25 | 6 | 10 | 4 | $1.2 \cdot 10^{-18}$ | $O_{11}$ | 19 | 121 | 9 | 2 | 2 | $1.9 \cdot 10^{-29}$ | $E_7$ | 50 | 133 | 27 | 2 | 2 | $4.3 \cdot 10^{-94}$ |
| $U_6$ | 20 | 36 | 8 | 12 | 6 | $2.0 \cdot 10^{-25}$ | $O_8^+$ | 22 | 64 | 6 | 24 | 8 | $5.3 \cdot 10^{-18}$ | $E_8$ | 166 | 248 | 57 | 1 | 1 | $3.2 \cdot 10^{-202}$ |

Table 5: For each family of Section 7.4: the number of isomorphism types of maximal subgroups is at most $c + \log_2 \log_2 q$, $|S| \leq q^r$, $m_1 \geq q^a$ for $q \geq 16$, and $|\operatorname{Out}(S)| = b'f$ with $b' \leq b$. $\tau^*$ is the largest number of divisors of an integer up to $b$. The last entry is $F(12)$, or $F(20)$ for $L_2$. The subscript of a classical family is the dimension $n$. The constants $c$ and $r$ are from [11, Tables 3 and 5], $a$ from their Tables 2 and 5, and $b$ from (R10).